\documentclass[11pt, oneside]{amsart}

\usepackage[T1]{fontenc}
\usepackage[utf8]{inputenc}
\usepackage{mathpazo}
\usepackage{tabularx}
\usepackage[a4paper,margin=25mm]{geometry}

\usepackage{hyperref}
\usepackage{booktabs}
\usepackage{xcolor}
\usepackage{tcolorbox}
\hypersetup{
    colorlinks,
    bookmarksdepth=3,
    linkcolor={red!50!black},
    citecolor={blue!50!black},
    urlcolor={blue!80!black}
}

\usepackage[all,cmtip]{xy}
\usepackage{graphicx}
\usepackage{tikz-cd}
\usetikzlibrary{decorations.pathreplacing,calc}
\usepackage{array}
\usepackage{amsthm,amssymb, amsfonts}
\usepackage{mathrsfs}

\usepackage{marginnote}

\newtheorem{theorem}{Theorem}[section]
\newtheorem{proposition}[theorem]{Proposition}
\newtheorem{corollary}[theorem]{Corollary}
\newtheorem{definition}[theorem]{Definition}
\newtheorem{lemma}[theorem]{Lemma}
\theoremstyle{remark}
\newtheorem{remark}[theorem]{Remark}
\newtheorem*{unnumremark}{Remark}
\newtheorem{example}[theorem]{Example}

\numberwithin{equation}{section}
\renewcommand{\geq}{\geqslant}

\renewcommand{\leq}{\leqslant}

\newcommand{\map}{\operatorname{Map}}

\newcommand{\OO}{\mathcal{O}}

\newcommand{\GM}{\mathbf{G}_{m}}

\newcommand{\St}{\operatorname{St}}

\newcommand{\aff}{\mathbf{A}}

\newcommand{\Mod}{\operatorname{Mod}}

\newcommand{\prf}{\operatorname{Perf}}

\newcommand{\shv}{\operatorname{Shv}}

\newcommand{\cC}{\mathscr{C}}

\newcommand{\zed}{\mathbf{Z}}

\newcommand{\idt}{\operatorname{id}}

\newcommand{\dl}{^{\vee}}

\newcommand{\an}{\mathrm{an}}

\newcommand{\ev}{\mathrm{ev}}
\newcommand{\bd}{\mathbf{d}}
\newcommand{\crr}{\mathrm{Corr}^\zed_P}
\newcommand{\eff}{\mathrm{Eff}}
\newcommand{\Nov}{\Lambda}
\newcommand{\pM}{\mathfrak{M}}
\newcommand{\st}{\mathrm{st}}
\newcommand{\pic}{\mathrm{pic}}
\newcommand{\Pic}{\mathrm{Pic}}
\newcommand{\rk}{\mathrm{rk}}
\newcommand{\pt}{\mathrm{pt}}

\newcommand{\Prp}{\mathsf P}
\newcommand{\triple}{\mathcal T}
\newcommand{\vT}{T^{\mathrm{vir}}}

\title[Quantum generalized cohomology I]{A framework for quantum generalized cohomology\\ Part~I. The quantum product}
\author{E.~Bouaziz}
\address[E.~Bouaziz]{Shanghai Institute for Mathematics and Interdisciplinary Sciences, Block~A, International Innovation Plaza, 657 Songhu Road, Yangpu District, Shanghai 200433, China}
\author{I.~Huq-Kuruvilla}
\author{Y.-P.~Lee}
\address[Y.-P.~Lee]{Institute of Mathematics, Academia Sinica, Taipei, Taiwan}

\begin{document}

\begin{abstract}
We introduce an axiomatic notion of a cohomology theory on derived stacks, which we call an \emph{$S$-theory}. For each $S$-theory and each smooth projective variety $X$ we construct an associative, graded-commutative product on the descendant space $S^*(X\times B\GM)$ completed over the Novikov ring of $X$. The construction uses only the induced operations on cohomology groups and applies, in particular, to ordinary rational cohomology, periodized algebraic $K_0$ and theories arising from suitably oriented $K(n)$-local ring spectra. The quantum multiplication on the descendant space is built from correspondences incorporating chains of rational curves as in the work of Givental and Lee on quantum $K$ theory. More novel are the kernels against which we push-pull - they are built from certain natural classes associated to tuples of line bundles, determined canonically for any $S$ theory, and applied here to node smoothing lines at gluing points on a chain. An idempotent lifting argument then gives quantum $S$-cohomology, a unital deformation of $S^*(X)$ with an invariant pairing. Under additional hypotheses we express the product in terms of three-point descendant correlators and a symmetric propagator determined by the formal group law and two-point correlators.
\end{abstract}

\maketitle

\section{Introduction}

Quantum cohomology originates in theoretical physics, in the study of topological field theories in two dimensions; see, e.g., the work of E.~Witten \cite{Witten} and of Dijkgraaf--Verlinde--Verlinde \cite{DVV}, and the references therein. The genus-zero three-point Gromov--Witten invariants of a smooth projective variety $X$ define a deformation of the cup product on $H^*(X)$ over the Novikov ring (and, in the big version, over the Frobenius coordinates as well). The associativity of this deformation is the WDVV (Witten--Dijkgraaf--Verlinde--Verlinde) equation. Mathematical foundations were given by Kontsevich--Manin \cite{KM} and Ruan--Tian \cite{RT}, and in algebraic geometry the construction rests on the virtual fundamental classes of moduli spaces of stable maps \cite{BF,Behrend,LT}.

The \emph{main goal of this paper} is to give a construction of quantum generalized cohomology. We will call a cohomology theory with the requisite properties an \emph{$S$-theory} (Section~\ref{sec:S-theories}), for no better reason than that we will use this letter to denote one.

Let $X$ be a smooth projective variety and fix an $S$-theory $S$. Write $\eff=\eff(X)$ for the monoid of effective curve classes. We call
\[
DS^*(X)=S^*(X\times B\GM)
\]
the \emph{descendant space}. We first define an associative, graded-commutative product $\star$ on $DS^*(X)[[\eff]]$ (Theorem~\ref{thm:assoc}). Now there is a unique $\star$-idempotent $u$ agreeing with $1$ modulo positive Novikov degree. Multiplying by $u$ we obtain a summand
\[
QS^*(X)=u\star DS^*(X)[[\eff]]
\]
with unit $u$. The point is that restriction along the section $X\to X\times B\GM$ classifying the trivial line identifies this summand, as a complete Novikov module, with $S^*(X)[[\eff]]$. Thus we obtain the sought-for deformation of the product on $S^*(X)$ (Theorem~\ref{thm:main}).

In subsequent work we plan to treat the bulk deformations, Frobenius metrics and notably \emph{quantum elliptic cohomology} over a global base, such as the moduli stack of elliptic curves, as well as its equivariant version. For the elliptic cohomology we have in mind the construction of Bouaziz and Khan \cite{BK}, which associates a cohomology theory to a one-dimensional commutative group scheme over a connective $E_\infty$-ring. For an elliptic curve the equivariant theory takes values in sheaves on the stack of $G$-bundles. Over $\mathbf C$, for connected reductive $G$, this lifts Grojnowski's theory \cite{Grojnowski} from the moduli space to the stack. See also Forero-Pulido and Tomasini \cite{CP} for an independent approach. A formal version of elliptic cohomology, Morava $E$-theory at height~$2$, already occurs in Example~\ref{ex:Morava} below. Over a global base one has to keep track of Thom twists and construct the corresponding pushforwards.

In this paper we use the term ``ordinary cohomology'' for a cohomology theory satisfying the dimension axiom, and ``cohomology'' for generalized cohomology.

\subsection{Associativity and inclusion--exclusion}
Recall the usual proof of associativity in ordinary cohomology. The inverse image of a boundary point of $\overline{M}_{0,4}\simeq\mathbf{P}^1$ in $\overline{M}_{0,4}(X,d)$ is a sum of virtual divisors indexed by splittings $d=d_1+d_2$. Its virtual class is the sum of the virtual classes of these divisors. A K\"unneth decomposition of the diagonal of $X$ then allows us to write each side of WDVV as a sum of products of three-point invariants. 

\begin{remark}
In our proof of WDVV we get $(a\star b)\star c$ directly, without ever using a K\"unneth decomposition. It may be worthwhile to spell this out in the familiar case of ordinary rational cohomology.

Write $M_n(d)$ for the space of $n$-pointed genus zero stable maps to $X$ of degree $d$, and $f_!$ for the pushforward map given by the relative virtual fundamental class. For $a,b\in H^*(X;\mathbf Q)$ put
\[
 a\star b=\sum_d Q^d(a\star b)_d,\qquad
 (a\star b)_d=(\ev_3)_!(\ev_1^*a\,\ev_2^*b).
\]
Now consider the diagram
\[
\begin{tikzcd}[column sep=large,row sep=large]
& \displaystyle\coprod_{d'+d''=d}
M_3(d')\times_X M_3(d'')
\arrow[dl,swap,"\mathrm{ev}_{123}\circ g"]
\arrow[dr,"\mathrm{ev}_4\circ g"]
\arrow[d,"g"]
& \\
X^3 & M_4(d)
\arrow[l,"\mathrm{ev}_{123}"]
\arrow[r,swap,"\mathrm{ev}_4"]
& X
\end{tikzcd}
\]
Here $\ev_{123}=(\ev_1,\ev_2,\ev_3)$ and $g$ glues the third marking on the left to the first on the right. Denote the projections on a given summand by $p_L,p_R$ and the evaluation maps on the two factors by $\ev_i^L,\ev_j^R$. Thus the third and fourth markings of the glued curve are the \emph{second} and \emph{third} markings on the right.

Let us apply the top correspondence to $a\boxtimes b\boxtimes c\in H^*(X,\mathbf{Q})^{\otimes 3}$. Put $A=(\ev_1^L)^*a\,(\ev_2^L)^*b$. The contribution of the summand indexed by $(d',d'')$ is
\[
\begin{aligned}
 (\ev_3^R p_R)_!\big(p_L^*A\,p_R^*(\ev_2^R)^*c\big)
 &= (\ev_3^R)_!\big((p_R)_!p_L^*A\,(\ev_2^R)^*c\big)\\
 &= (\ev_3^R)_!\big((\ev_1^R)^*(\ev_3^L)_!A\,(\ev_2^R)^*c\big)\\
 &= \big((a\star b)_{d'}\star c\big)_{d''}.
\end{aligned}
\]
We have used the projection formula for $p_R$ and then base change for the  fiber product defining $M_3(d')\times_X M_3(d'')$. Summing over $d'+d''=d$ we get the coefficient of $Q^d$ in $(a\star b)\star c$.

Now let $s:M_4(d)\to\overline M_{0,4}$ denote stabilization and $p(12|34)$ the boundary point separating the first two markings from the last two. We have
\[
 g_!1=s^*[p(12|34)].
\]
Indeed, by base change the right hand side is the Gysin image of the unit on the derived fiber. Now apply Lemma~\ref{baby WDVV}, observing that in ordinary cohomology $K_1=1$ and $K_r=0$ for $r>1$. Thus by the projection formula we get the same answer by inserting $s^*[p(12|34)]$ in the bottom correspondence. Replacing $12|34$ by $23|14$ gives the coefficient of $Q^d$ in $a\star(b\star c)$ by the same calculation.\footnote{For homogeneous inputs the cyclic permutation gives $(-1)^{|a|(|b|+|c|)}(b\star c)\star a=a\star(b\star c)$, by graded commutativity, which follows by interchanging the first two markings.} The two point classes agree on $\overline M_{0,4}\simeq\mathbf P^1$, whence associativity.
\end{remark}

In quantum $K$-theory, following A.~Givental \cite{GiventalWDVV} and Y.-P.~Lee \cite{LeeQK}, we replace intersection numbers by holomorphic Euler characteristics of sheaves on spaces of stable maps. Already in taking the above sum we are in some trouble. Indeed for a normal crossings divisor $D=\sum_i D_i$ we have to correct $\sum_i[\OO_{D_i}]$ by inclusion--exclusion over the strata $D_J=\bigcap_{j\in J}D_j$ to get the class of its structure sheaf. Now Givental defines the quantum $K$-product using the inverse of the \emph{quantum pairing}
\[
G(a,b)=g(a,b)+\sum_{d\neq 0}Q^d\langle a,b\rangle_{0,2,d}
\]
in place of the inverse of the classical pairing $g$. Expanding $G^{-1}$ as a geometric series gives an alternating sum over chains of two-pointed stable maps, precisely the corrections required by inclusion--exclusion.

For other generalized cohomology theories, notably complex cobordism, Coates--Givental \cite{CG} (see also \cite{HK}) studied ``fake'' quantum invariants by relating them to ordinary ones via quantum Riemann--Roch.

\subsection{Relation to symplectic approaches}
Abouzaid--Blumberg \cite{AB} proved a version of the Arnold conjecture over fields of positive characteristic by constructing Floer homology with coefficients in Morava $K$-theories; the key feature of Morava $K$-theory that makes this possible is that, for classifying spaces of finite groups, the norm map from its homology to its cohomology is an equivalence (Tate vanishing). This Tate vanishing phenomenon is also what underlies our Tate-triviality hypothesis in Section \ref{sec:production}, and through it the $K(n)$-local examples of $S$-theories.

Abouzaid--McLean--Smith \cite{AMS21} constructed global Kuranishi charts for moduli spaces of genus-zero pseudo-holomorphic spheres in a closed symplectic manifold. They used them to prove that the generalized cohomology of the total space of a Hamiltonian fibration over $S^2$ splits additively for every complex-oriented theory, complex cobordism included, extending the result of Lalonde--McDuff--Polterovich \cite{LMP} for rational cohomology. Global Kuranishi charts in all genera were then constructed by Abouzaid--McLean--Smith \cite{AMS24} and, independently, by Hirschi--Swaminathan \cite{HiS}.

Most relevant to the present paper, in \cite{AMS24} Abouzaid, McLean and Smith constructed, for any closed symplectic manifold $X$, Gromov--Witten-type invariants valued in complex $K$-theory and in any complex-oriented cohomology theory that is $K(n)$-local for some Morava $K$-theory. They showed that these invariants satisfy a version of the Kontsevich--Manin axioms, proved a splitting axiom, and thereby defined quantum $K$-theory and its analogue for such $K(n)$-local theories (for odd primes $p$) as graded-commutative deformations of the corresponding cohomology rings, with a quantum product that involves the formal group of the underlying theory. They correct the virtual fundamental class of the three-pointed moduli space by a power series, determined by the formal group law, in the divisors where the output marking lies on a bubble. In our construction the correction at that marking is a sum over chains of two-pointed stable maps. Their formalism of \emph{counting theories} on global Kuranishi charts covers both $K$-theory and $K(n)$-local theories.

Abouzaid and Bai \cite{AbBai} proved that the natural map from complex bordism to the bordism of stably complex derived orbifolds splits as a map of homology theories. The splitting replaces a derived orbifold by a stably complex manifold, obtained by perturbing the defining section and resolving the singularities of its zero locus with functorial algorithms from algebraic geometry. Applied to global Kuranishi charts, it assigns to every closed symplectic manifold $X$ Gromov--Witten classes in the complex bordism of $\overline M_{g,n}\times X^n$. Unlike the rational invariants of \cite{CG}, these classes are integral and are represented by manifolds. Composing with a complex orientation $MU\to E$ gives invariants with values in any complex-oriented theory $E$. These classes do not yet give a quantum product. The resolution algorithms are not compatible with products, the splitting is not known to be multiplicative, and whether the invariants satisfy the Kontsevich--Manin axioms, in particular the splitting axiom, is open \cite[Remark~9.4]{AbBai}. Complex cobordism is not covered by Theorem~\ref{thm:production}. There finite automorphism groups are handled by Tate-triviality, and $\Mod_{MU}$ is not Tate-trivial (Remark~\ref{rem:Tateconn}). Abouzaid--Bai remove the isotropy by resolution instead. We do not know how their invariants, mapped to a theory covered here, compare with ours or with those of \cite{AMS24}.

\subsection{Main features of the construction}
We work with a smooth projective target $X$ and quasi-smooth derived moduli stacks of stable maps. Khan's virtual classes \cite{KhanVFC} give the pushforwards in our sheaf-theoretic examples. Our axioms play a role similar to the counting theories of Abouzaid--McLean--Smith \cite{AMS24}. We leave a comparison of the two constructions in the cases where both apply to future work.

Mann and Robalo recover Givental--Lee quantum $K$-theory using correspondences of derived stacks of stable maps \cite{MR}. A similar geometric setup is employed here. The formal group law of the cohomology theory in question enters by way of certain inclusion--exclusion classes $K_J$.

Roughly speaking, an $S$-theory is a cohomology theory on derived stacks with pushforwards along proper quasi-smooth morphisms representable by Deligne--Mumford stacks. We use correspondences to specify the functoriality, whence base change and the projection formula. We demand in addition homotopy invariance on smooth stacks and the projective bundle formula.

Now given a finite collection of line bundles $\{L_i\}_{i\in I}$, the projective bundle formula supplies us with universal classes $K_J$ such that
\[
e\Big(\bigotimes_{i\in I}L_i\Big)=\sum_{\emptyset\neq J\subseteq I}K_J(\{L_j\})\prod_{j\in J}e(L_j)
\]
(Section~\ref{sec:KJ}). For two line bundles we recover the mixed term of the formal group law whenever it can be evaluated. In ordinary cohomology $K_J=0$ for $|J|\geq 2$ and in $K$-theory $K_J=(-1)^{|J|-1}\beta^{|J|-1}$. Applying this formula to the four-pointed boundary we obtain a sum over chains for the pushforward of the unit (Lemma~\ref{baby WDVV}). The chains entering our product (Definition~\ref{def:star}) are of the form
\[
M_3(d_0)\times_X M_2(d_1)\times_X\cdots\times_X M_2(d_r)\times B\GM,
\]
and we evaluate $K_{r+1}$ on the $r$ normal lines at the nodes and one further line at the outgoing point. Since we simply take fiber products over $X$ we can dispense with a K\"unneth decomposition of the diagonal. In $K$-theory, suppressing the Bott element, we get back the alternating signs in $G^{-1}$. By base change and the projection formula we recognize the contributions of the splittings $12|34$ and $23|14$ as the two ways of iterating $\star$ (Theorem~\ref{thm:assoc}).

What is this last line? The question matters since in general $K_J$ depends on the line bundles themselves. At a node we tensor the tangent lines of the two branches. At the outgoing point we have only one branch, so we tensor its tangent line with the dual of the universal line on $B\GM$. We call the result the \emph{pending normal}. When we insert the output into another stable map, the universal line pulls back to the cotangent line at the receiving marking. The pending normal then becomes the normal line of the new node.

Thus even the product of two primary classes, i.e.\ classes pulled back from $X$, may depend on the outgoing line. Modulo positive Novikov degree, however, multiplication by $1$ is just projection onto the primary classes. Recall that $u$ is the unique $\star$-idempotent lifting $1$ (Proposition~\ref{prop:unique}). Thus $a\mapsto u\star a$ lifts this projection and has image $QS^*(X)$ (Theorem~\ref{thm:main}).

The same four-point calculation shows that inserting $u$ in the three-point correlator gives an invariant pairing on $QS^*(X)$ (Proposition~\ref{prop:pairing}). Under the hypotheses of Appendix~\ref{app:coordinates} we recover the product by contracting the three-point descendant correlator with a \emph{descendant propagator} $\Prp$. The terms of $\Prp$ are chains of two-point correlators weighted by coefficients of the formal group law. Reversing the chains we see that $\Prp$ is symmetric. Its projection to the quantum summand is the inverse pairing (Corollary~\ref{cor:inversepairing}), giving in ordinary cohomology and in $K$-theory the inverse Poincar\'e pairing and Givental's $G^{-1}$ respectively, suppressing the Bott element in the latter case.

\subsection{A guide for the reader}\label{subsec:guide}
The reader who wishes to get on with the quantum product can read the remark following Definition~\ref{def:S} and go straight to Section~\ref{sec:KJ}. We recall a little homotopy theory in Section~\ref{sec:background} and explain in Section~\ref{sec:S-theories} how to get the operations on cohomology groups from correspondences. We state Theorem~\ref{thm:production} on cochains and sketch its proof, omitting the higher coherences.

In Sections~\ref{sec:KJ} and~\ref{sec:chains} we apply inclusion--exclusion to the four-pointed boundary. We use the resulting sum over chains in Section~\ref{sec:product} to prove associativity. In Section~\ref{sec:QS} we construct the quantum summand and its invariant pairing. Appendix~\ref{app:coordinates} gives a description in terms of correlators and can be read after Section~\ref{sec:QS}. Table~\ref{tab:dictionary} is a short dictionary.

\begin{table}[ht]
\centering
\renewcommand{\arraystretch}{1.25}
\small
\begin{tabularx}{\textwidth}{>{\raggedright\arraybackslash}X >{\raggedright\arraybackslash}X >{\raggedright\arraybackslash}p{2.2cm}}
\toprule
Classical notion & In this paper & Where\\
\midrule
cohomology ring $H^*(X;\mathbf Q)$ & $S^*(X)=\mathsf H^*_{\cC}(S(X))$ & \S\ref{subsec:inf}, \S\ref{subsec:spelling}\\
cochain complex up to quasi-isomorphism & object of a stable $\infty$-category $\cC$, e.g.\ $\Mod(\mathbf Q)$ & \S\ref{subsec:inf}\\
graded-commutative ring structure & $S(X)\in\mathrm{CAlg}(\cC)$ & \S\ref{subsec:calg}\\
degree shift, Tate twist & decorated stack $(X,n)$, with $S(X,n)\simeq S(X)[2n]$ for constant $n$ & Rem.\ \ref{rem:Xn}\\
pullback $f^*$ along $f:X\to Y$ & induced by the correspondence $Y\xleftarrow{f}X\xrightarrow{\idt}X$ & \S\ref{subsec:spelling}\\
Gysin map, integration along the fibers & $f^S_!:S^k(X)\to S^{k-2v_f}(Y)$ & \S\ref{subsec:sixfunctors}, \S\ref{subsec:spelling}\\
virtual fundamental class $[M]^{\mathrm{vir}}$ & natural transformation $f^*[2v]\Rightarrow f^!$ & \S\ref{subsec:sixfunctors}\\
first Chern class $c_1(L)$ & Euler class $e(L)=z^*z_!1$ & \S\ref{subsec:spelling}\\
$c_1(L\otimes M)=c_1(L)+c_1(M)$ & $e(L\otimes M)=F(e(L),e(M))$ when defined, and the classes $K_J$ & \S\ref{subsec:fgl}, \S\ref{sec:KJ}\\
$\overline M_{0,n}(X,d)$ & $M_n(d)$, a quasi-smooth derived stack & \S\ref{sec:chains}\\
$\psi$-classes, descendants $\tau_k(\gamma)$ & $e(L_i)$; classes in $DS^*(X)=S^*(X\times B\GM)$ & \S\ref{sec:chains}, \S\ref{sec:product}\\
Novikov variables $q^d$ & $Q^d\in\Nov=S^*(\pt)[[\eff]]$ & \S\ref{subsec:Novikov}\\
inverse pairing $g^{-1}$ in WDVV & contraction by the descendant propagator $\Prp$ & \S\ref{sec:product}, App.\ \ref{app:coordinates}\\
Givental's inverse quantum pairing $G^{-1}$ & the propagator in $K$-theory & App.\ \ref{app:coordinates}\\
unit $1$, string vector & the idempotent $u$ & \S\ref{sec:QS}\\
\bottomrule
\end{tabularx}
\caption{A dictionary between classical notions and the notions used in this paper.}\label{tab:dictionary}
\end{table}

In Part~II \cite{PartII} we study bulk deformations of quantum $S$-cohomology, the computation of $u$ by the string equation and the question of flat Frobenius metrics.

\subsection*{Conventions} A stack will mean a derived Artin stack locally of finite type over $\mathbf C$. Our notation is \emph{fully derived} throughout. In particular fiber products, intersections and moduli spaces are derived unless otherwise specified. We specify in Section~\ref{sec:S-theories} which stacks we take cohomology of. We work with $\infty$-categories in discussing sheaves and correspondences and with ordinary categories on passing to graded groups. Here we use the Koszul sign $(-1)^{|a||b|}$ whenever we interchange homogeneous $a,b$, in particular in speaking of commutativity. Our targets are smooth projective varieties of pure dimension.

We usually suppress the superscript $S$ in the Gysin map $f^S_!$ when there is no danger of confusing it with the sheaf-theoretic $f_!$. 
\subsection*{Acknowledgments} We thank Adeel Khan for explaining the material of Subsection~\ref{sec:production} to us. We also thank Melissa Liu, Mark McLean and Ivan Smith for feedback. 
The third author is supported by a grant from NSTC, Taiwan.

\subsection*{Statement on LLM usage} Large language models (LLMs), in particular ChatGPT (models 5.6 Sol and 6 Astra) and Claude (Opus 5.5), were used to search the literature, to check, develop and refine proofs, to teach the authors some homotopy theory and to help with editing. The main ideas originated with the authors, who take full responsibility for the content of the paper.

\section{Background for readers outside homotopy theory}\label{sec:background}

We recall here, rather informally, a few notions from homotopy theory. As far as possible we explain what these amount to in the familiar case of ordinary cohomology with rational coefficients. For higher categories and higher algebra we refer to \cite{HTT,HA}, for complex-oriented cohomology theories to \cite{Ravenel} and for the six functorology to \cite{Volpe,Scholze}.

\subsection{\texorpdfstring{$\infty$}{Infinity}-categories and stable \texorpdfstring{$\infty$}{infinity}-categories}\label{subsec:inf}
In homological algebra one works with chain complexes up to quasi-isomorphism. The ordinary derived category $D(\mathbf Q)$ retains morphisms up to homotopy. In passing to a triangulated homotopy category one generally loses the coherent choices used to form cones functorially and to glue local data. An \emph{$\infty$-category} remedies this by remembering, instead of sets of morphisms, \emph{spaces} of morphisms, with composition associative up to specified, coherent homotopies. 

A \emph{stable} $\infty$-category is the $\infty$-categorical analogue of a triangulated category: it has a zero object, a shift functor $O\mapsto O[1]$ that is an equivalence, and its homotopy category is triangulated, with distinguished triangles coming from cofiber sequences. The basic example is $\Mod(R)$, the $\infty$-category of chain complexes of $R$-modules up to quasi-isomorphism, for a commutative ring $R$; its homotopy category is the derived category $D(R)$.

For an object $O$ of a stable symmetric monoidal $\infty$-category $\cC$ with unit $\mathbf 1$, the groups
\[
\mathsf H^j_\cC(O)=\pi_0\map(\mathbf 1,O[j])
\]
play the role of cohomology groups. For $\cC=\Mod(\mathbf Q)$ and $O$ a cochain complex, $\mathsf H^j_\cC(O)$ is the usual $j$th cohomology group of $O$. In particular, if $O=C^*(X;\mathbf Q)$ is the complex of rational cochains on $X$, then $\mathsf H^j_\cC(O)=H^j(X;\mathbf Q)$. This is how we pass from objects to cohomology groups throughout.

An $\infty$-category is \emph{presentable} if it has all small colimits and is generated under colimits by a small set of suitably compact objects; examples are $\Mod(R)$, spectra (Subsection \ref{subsec:spectra}), and categories of sheaves valued in these. A symmetric monoidal $\infty$-category is \emph{presentably symmetric monoidal} if it is presentable and its tensor product preserves colimits separately in each variable \cite[\S4.8.1]{HA}. 

\subsection{Spectra and generalized cohomology theories}\label{subsec:spectra}
A \emph{generalized cohomology theory} is a sequence of functors $E^n$ from spaces to abelian groups satisfying the Eilenberg--Steenrod axioms except possibly the dimension axiom, which demands that $E^n(\pt)=0$ for $n\neq0$. By Brown representability such a theory is represented by a \emph{spectrum} $E$, a sequence of pointed spaces $E_n$ with equivalences $E_n\simeq\Omega E_{n+1}$, via $E^n(X)=[X_+,E_n]$. Spectra form a presentably symmetric monoidal stable $\infty$-category $\mathbf{Sp}$, whose tensor product is the smash product. Examples include:
\begin{itemize}
\item \emph{Ordinary cohomology} $H\mathbf Q$ or $H\mathbf Z$, which satisfies the dimension axiom. Modules over $H\mathbf Q$ in spectra are the same as $\Mod(\mathbf Q)$.
\item \emph{Complex $K$-theory} $KU$, with $\pi_*KU=\mathbf Z[\beta^{\pm1}]$ and $|\beta|=2$ (Bott periodicity).
\item \emph{Complex cobordism} $MU$, whose coefficient ring $\pi_*MU$ is the Lazard ring.
\item \emph{Morava $K$-theories} $K(n)$, for a prime $p$ and $n\geq1$, with $\pi_*K(n)=\mathbf F_p[v_n^{\pm1}]$ and $|v_n|=2(p^n-1)$, and the related \emph{Morava $E$-theories} $E_n$.
\item \emph{Elliptic cohomology theories}, associated with elliptic curves, and the spectrum of topological modular forms; see \cite{LurieEll} for a survey of the classical and derived-algebraic approaches, and \cite{BK} for a recent construction of equivariant elliptic cohomology via loop spaces.
\end{itemize}
A \emph{commutative ring spectrum} $E$ gives a cohomology theory with products, and the $\infty$-category $\Mod_E(\mathbf{Sp})$ of $E$-modules is again presentably symmetric monoidal and stable. When $E=H\mathbf Q$ this recovers $\Mod(\mathbf Q)$.

\subsection{Complex orientations and formal group laws}\label{subsec:fgl}
A multiplicative cohomology theory $E$ is \emph{complex oriented} if it is equipped with a class $x\in \tilde E^2(\mathbf{CP}^\infty)$ restricting to the canonical generator of $\tilde E^2(\mathbf{CP}^1)\cong E^0(\pt)$. One then has $E^*(\mathbf{CP}^\infty)\cong E^*(\pt)[[x]]$, and every complex line bundle $L$ on a space $Y$ has a first Chern class, or \emph{Euler class}, $e(L)\in E^2(Y)$, the pullback of $x$ along the classifying map $Y\to\mathbf{CP}^\infty$. The class $x$ also gives Thom classes, and hence Gysin maps along proper complex-oriented maps.

The key point, due to Quillen \cite{Quillen}, is that the Euler class of a tensor product is not additive in general. Instead
\[
e(L\otimes M)=F\big(e(L),e(M)\big)
\]
for a power series $F(u,v)=u+v+\sum_{i,j\geq1}c_{ij}u^iv^j$ with coefficients in $E^*(\pt)$. The properties of $\otimes$ make $F$ a (commutative, one-dimensional) \emph{formal group law}: $F(u,0)=u$, $F(u,v)=F(v,u)$ and $F(F(u,v),w)=F(u,F(v,w))$. There is a unique power series $\iota(u)$, the formal inverse, with $F(u,\iota(u))=0$, and $e(L\dl)=\iota(e(L))$. Examples include:
\begin{itemize}
\item \emph{Ordinary cohomology}: $F(u,v)=u+v$, the additive formal group law.
\item \emph{$K$-theory}, with $e(L)=\beta^{-1}(1-L\dl)$: $F(u,v)=u+v-\beta uv$, the multiplicative formal group law.
\item \emph{Complex cobordism}: the universal formal group law. Quillen's theorem identifies $\pi_*MU$ with the Lazard ring, which classifies formal group laws \cite{Quillen}.
\item \emph{Morava $K$-theory $K(n)$}: a formal group law of height $n$ over $\mathbf F_p[v_n^{\pm1}]$. Morava $E$-theory carries its universal deformation, the Lubin--Tate formal group.
\item \emph{Elliptic cohomology}: the formal group of an elliptic curve. For the Jacobi quartic $y^2=R(x):=1-2\delta x^2+\epsilon x^4$ it is given by Euler's addition law $F(u,v)=\dfrac{u\sqrt{R(v)}+v\sqrt{R(u)}}{1-\epsilon u^2v^2}$.
\end{itemize}
For an $S$-theory we can define the Euler class of a line bundle simply by $e(L)=z^*z_!1$, where $z$ is the zero section. In Section~\ref{sec:KJ} we shall see how much of the formula for $e(L\otimes M)$ follows from the projective bundle formula alone. Its relation with the power series $F$ is made precise in Lemma~\ref{lem:KJTheta}.

\begin{remark}
For a locally free sheaf $E$ on $X$ we take its total space to be $\operatorname{Spec}_X\operatorname{Sym}_{\OO_X}(E^\vee)$.
\end{remark}

\emph{Thom classes and the $J$-homomorphism.} For enumerative geometers, the most familiar form of an orientation is the Thom isomorphism. A complex vector bundle $V\to Y$ of rank $r$ has a Thom space $\mathrm{Th}(V)$, obtained by compactifying each fiber to a sphere $S^{2r}$ and collapsing the points at infinity. A complex orientation of $E$ provides a Thom class $u_V\in\tilde E^{2r}(\mathrm{Th}(V))$ inducing an isomorphism $E^*(Y)\cong\tilde E^{*+2r}(\mathrm{Th}(V))$. The Euler class is the restriction of $u_V$ to the zero section, and Gysin maps are built from Thom classes. Before collapsing the infinity section one has a sphere bundle over $Y$. Stabilizing it fiber by fiber gives an invertible family of spectra, the \emph{Thom twist} of $V$. The \emph{$J$-homomorphism} is the construction sending $V$ to this twisted sphere. It converts direct sums of bundles into fiberwise smash products. The name goes back to Whitehead's classical $J$-homomorphism $\pi_k(O(n))\to\pi_{n+k}(S^n)$, which records how the Thom space of a vector bundle over a sphere fails to split. An orientation is a coherent way of untwisting all these spheres, identifying the Thom twist of every $V$ with a plain shift by $2\,\mathrm{rk}\,V$, compatibly with direct sums. The untwisting must respect the higher symmetries of direct sums. For module spectra an $E_\infty$ complex orientation supplies this coherence (Lemma~\ref{lem:orientation}). Subsection \ref{subsubsec:thom} phrases this sheaf-theoretically: the Thom object $\tau_E$ is an invertible sheaf, $J_X$ sends $E$ to $\tau_E$, and an orientation of $\cC$ trivializes all the $\tau_E$ coherently. 

\subsection{Commutative algebras}\label{subsec:calg}
In an $\infty$-category, ``commutative'' must be understood up to coherent homotopy. The cup product on the cochain complex $C^*(X;\mathbf Q)$, for instance, is commutative only up to homotopy, and those homotopies are themselves related by higher homotopies. A \emph{commutative algebra object} of a symmetric monoidal $\infty$-category $\cC$, also called an \emph{$E_\infty$-algebra}, is an object with a multiplication that is commutative and associative up to a coherent system of homotopies \cite[\S2.1.3, \S3.1]{HA}. They form an $\infty$-category $\mathrm{CAlg}(\cC)$. For $\cC=\Mod(\mathbf Q)$, commutative algebra objects are modeled by commutative differential graded $\mathbf Q$-algebras; this description uses rational coefficients. For $\cC=\mathbf{Sp}$ they are the $E_\infty$-ring spectra, which admit strict commutative models in suitable categories of spectra \cite[\S15]{MMSS}. Passing to cohomology, a commutative algebra object $A$ gives a graded-commutative ring $\mathsf H^*_\cC(A)$.

A functor $F:\mathcal A\to\mathcal B$ between symmetric monoidal $\infty$-categories is \emph{lax symmetric monoidal} if it is equipped with coherent maps $F(a)\otimes F(b)\to F(a\otimes b)$ and $\mathbf 1\to F(\mathbf 1)$, which are not required to be equivalences. For cochains these maps are the cross product $C^*(X)\otimes C^*(Y)\to C^*(X\times Y)$, and requiring them to be equivalences would amount to a K\"unneth theorem. A lax symmetric monoidal functor carries commutative algebra objects to commutative algebra objects. We shall use this observation in Subsection~\ref{subsec:spelling} to obtain the cup product on $S(X)$.

\subsection{Six-functor formalisms}\label{subsec:sixfunctors}
Classically, a continuous map $f:X\to Y$ of locally compact spaces induces functors between derived categories of sheaves: pullback $f^*$, pushforward $f_*$, pushforward with compact supports $f_!$, and the exceptional pullback $f^!$, together with the tensor product and internal Hom. These satisfy:
\begin{itemize}
\item adjunctions $f^*\dashv f_*$ and $f_!\dashv f^!$;
\item $f_!=f_*$ when $f$ is proper, and $f^!=f^*$ when $f$ is an open embedding;
\item \emph{base change}: for a fiber square with $g':X'\to X$, $f':X'\to Y'$, $g:Y'\to Y$, one has $g^*f_!\simeq f'_!g'^*$;
\item the \emph{projection formula} $f_!(A\otimes f^*B)\simeq f_!A\otimes B$.
\end{itemize}
A \emph{six-functor formalism} is a coherent packaging of these operations and relations; see \cite{Scholze} for a modern account and \cite{Volpe} for the case of locally compact Hausdorff spaces and arbitrary presentable coefficients.

The four basic invariants of a space are obtained from the constant sheaf $\mathbf 1$: writing $p:X\to\pt$,
\[
p_*p^*\mathbf 1,\quad p_!p^*\mathbf 1,\quad p_*p^!\mathbf 1,\quad p_!p^!\mathbf 1
\]
are cochains, compactly supported cochains, Borel--Moore chains and chains, respectively (see Subsection \ref{sec:production}). Poincar\'e--Verdier duality is the statement that for a complex manifold $X$ of dimension $n$ with coefficients oriented for complex vector bundles one has $p^!\mathbf 1\simeq\mathbf 1[2n]$.

\emph{Gysin maps.} For a proper map $f:X\to Y$ of compact complex manifolds of relative dimension $v$, the classical Gysin map $f_!:H^k(X)\to H^{k-2v}(Y)$ is ``Poincar\'e dualize, push forward in homology, dualize back''. In the six-functor language it is the composite
\[
p^X_*\mathbf 1[2v]\simeq p^Y_*f_*f^*\mathbf 1[2v]\simeq p^Y_*f_!f^*\mathbf 1[2v]\xrightarrow{\ [f]\ }p^Y_*f_!f^!\mathbf 1\xrightarrow{\ \mathrm{counit}\ }p^Y_*\mathbf 1,
\]
where $[f]:f^*[2v]\Rightarrow f^!$ is the fundamental class transformation for the complex orientation. On the unit this is the relative duality isomorphism for manifolds. Its value on an arbitrary sheaf need not be invertible. For instance, for the inclusion $i$ of a point into a complex curve, the transformation on $i_*\mathbf Q$ is a map from $\mathbf Q[-2]$ to $\mathbf Q$. The last arrow of the display is integration, given by the counit. For a quasi-smooth morphism one uses the virtual fundamental class in the same position \cite[Construction~3.6 and Remark~3.8]{KhanVFC}. For a map to a point this gives a class of degree $2v$ in Borel--Moore homology. Subsection~\ref{sec:production} explains the properness comparison needed for stacks and the separate construction in algebraic $K$-theory.

\subsection{Localization and Tate vanishing}\label{subsec:tate}
Moduli spaces of stable maps are Deligne--Mumford stacks: points may have finite automorphism groups. In rational cohomology, and assuming properness, we can integrate over such a space and integration involves denominators, to wit $$\int_{BG}1=\frac{1}{|G|}.$$ Sheaf theoretically the point is that for a morphism $f$ representable by proper DM stacks the natural forgetting supports morphism $$f_!\Rightarrow f_*$$ is an equivalence. In the case of the space $BG$, with $G$ a finite group, and applied to an object $$V\in \shv(BG)\simeq\mathrm{Rep}(G),$$ this says simply that the \emph{norm map} from coinvariants to invariants,
\[
\mathrm N:V_{hG}\longrightarrow V^{hG},
\]
is an equivalence. Rationally this holds by averaging over $G$. Integrally it fails, all the more so spherically, and its failure is measured by, or rather \emph{defines} Tate cohomology.

Remarkably, there are categories of coefficients other than $\Mod(\mathbf Q)$ in which the norm map is always an equivalence: the categories of $K(n)$-local spectra and their module categories, by results of Greenlees--Sadofsky, Hovey--Sadofsky and Hopkins--Lurie \cite{GS,HS,HL}. We explain what $K(n)$-local means below. We call coefficient categories with this property \emph{Tate-trivial} (Subsection \ref{sec:production}). This property supplies the comparison between the two direct images needed for our sheaf construction on proper Deligne--Mumford stacks. The same phenomenon underlies the use of Morava $K$-theory in Floer theory by Abouzaid--Blumberg \cite{AB}.

\emph{What ``$K(n)$-local'' means.} Fix a spectrum $E$. A map of spectra is an \emph{$E$-equivalence} if it induces an isomorphism on $E$-homology, and a spectrum $Y$ is \emph{$E$-local} if every $E$-equivalence induces a bijection on maps into $Y$; equivalently, $Y$ receives no nonzero maps from spectra with vanishing $E$-homology. Every spectrum $X$ has a best $E$-local approximation $X\to L_EX$, its \emph{Bousfield localization} \cite{Ravenel}. Two familiar examples: for $E=H\mathbf Q$, $L_EX$ is the rationalization $X_{\mathbf Q}=X\wedge H\mathbf Q$ of $X$, characterized by $\pi_*(X_{\mathbf Q})=\pi_*(X)\otimes\mathbf Q$, and the $H\mathbf Q$-local spectra are just rational chain complexes; for $E$ the mod $p$ Moore spectrum, $L_E$ is $p$-completion. The case of interest here is $E=K(n)$, for a prime $p$ and $n\geq1$. Its formal group law has \emph{height} $n$, meaning that the $p$-series $F(x,F(x,\ldots,x))$ ($p$ terms) begins with $v_nx^{p^n}$. By convention $K(0)=H\mathbf Q$, so that $K(0)$-local means rational, while $p$-adic complex $K$-theory is a basic example at height $1$ (for instance $L_{K(1)}KU$ is the $p$-completion of $KU$), and height $2$ is where $p$-adic phenomena attached to supersingular elliptic curves appear. Morava $E$-theory $E_n$, whose formal group is the universal deformation of a height-$n$ formal group, is $K(n)$-local. See \cite{HovStr} for a systematic treatment.

Over an algebraically closed field of characteristic $p$, one-dimensional formal groups of finite height are classified by their height. Fix a formal group of height $n$. Its deformations (with a chosen identification of the special fiber) are classified by the Lubin--Tate ring $\pi_0E_n$. The Morava stabilizer group acts by changing this identification. For the formal group of a supersingular elliptic curve, $n=2$. Our elliptic example thus lives on a formal neighborhood of a supersingular point.

Hopkins and Lurie \cite{HL} prove that in $K(n)$-local spectra the norm identifies colimits with limits over any $\pi$-finite space. We use this for $BG$ with $G$ finite, even when $p$ divides $|G|$. 

\subsection{Correspondences}\label{subsec:corr}
A \emph{correspondence} from $X$ to $Y$ is a diagram $X\xleftarrow{f}W\xrightarrow{g}Y$. We compose $X\leftarrow W\rightarrow Y$ and $Y\leftarrow W'\rightarrow Z$ by taking the fiber product, obtaining $X\leftarrow W\times_YW'\rightarrow Z$. Given a six-functor formalism we associate to a correspondence the functor $g_!f^*$, as for an integral transform or a Fourier--Mukai kernel. To compose two such functors we have to interchange a pullback and a pushforward, which is precisely what base change does for us. In Section~\ref{sec:S-theories} we proceed in the other direction. We start with a lax symmetric monoidal functor on correspondences and extract from it pullbacks, pushforwards, base change and the projection formula with all their compatibilities.

\section{\texorpdfstring{$S$}{S}-theories}\label{sec:S-theories}

\subsection{Some words on the axiomatics}
Roughly speaking we want to associate to each stack a commutative algebra object equipped with some functoriality \emph{data} which are then subject to \emph{conditions}. Our choice of axiomatics is dictated almost entirely by what is needed for the constructions below to be \emph{grammatically} and then \emph{mathematically} valid. Thus to write down the product we have to pull back by evaluation maps, multiply and push forward. To prove associativity we will want, amongst other things, to interchange a pullback and a pushforward.

As is usual we package this functoriality in the language of correspondences and call the resulting object a pre-$S$-theory. In Subsection~\ref{subsec:spelling} we spell out what this gives us and what more we demand of a pre-$S$-theory in order to call it an $S$-theory.

In practice these theories arise from considerably more structured objects.

\begin{example} To illustrate the last sentence, consider the map
\[
S(X)[2v]\xrightarrow{f^S_!} S(Y)
\]
for a proper quasi-smooth morphism $f:X\to Y$ of virtual relative dimension $v$ representable by DM stacks. Take for instance $S(X)=C^*(X;\mathbf Q)$.
By this we mean rational cochains on $X$, considered as the object
$p^X_*\mathbf 1\in\Mod(\mathbf{Q})$, where $\mathbf 1$ is the constant sheaf on $X$ and
$p^X:X\to\pt$ is the projection. Its cohomology groups are of course
$H^*(X;\mathbf{Q})$. Even here the construction of the above map is rather substantial. Ordinary Poincar\'e duality does not suffice for singular or derived $X$. We use the relative virtual fundamental class, considered as a transformation $f^*[2v]\Rightarrow f^!$ of functors
\[
\shv(Y,\mathbf{Q})\to \shv(X,\mathbf{Q}),
\]
together with the forgetting supports isomorphism $f_!\simeq f_*$ (here we use rational coefficients, cf.\ Lemma~\ref{lem:forget}). From this we have
\begin{equation}\label{eq:pushQ}
\begin{split}
C^*(X;\mathbf Q)[2v]&=p^X_*\mathbf 1[2v]\simeq p_*^Yf_*f^*\mathbf 1[2v]\simeq p^Y_*f_!f^*\mathbf 1[2v]\\
&\xrightarrow{\mathrm{VFC}} p^Y_*f_!f^!\mathbf 1\xrightarrow{\mathrm{counit}}p_*^Y\mathbf 1=C^*(Y;\mathbf Q).
\end{split}
\end{equation}
The last arrow is the counit of $f_!\dashv f^!$ and plays the role of integration along the fibers of $f$. Compare the classical Gysin map in Subsection~\ref{subsec:sixfunctors}.
So in this case our pushforward is extracted from the six-functor formalism for rational sheaves.
\end{example}

\subsection{Pre-\texorpdfstring{$S$}{S}-theories}\label{subsec:coherent}

We fix a presentably symmetric monoidal stable category $\cC=(\cC,\otimes)$. The reader can take $(\cC,\otimes)=(\Mod(\mathbf{Q}),\otimes_\mathbf{Q})$ as a particularly simple example.\footnote{See Subsection \ref{subsec:inf} for the meaning of ``presentably symmetric monoidal''.}
For our purposes we can take $\St$ to be the category of quasi-compact, quasi-separated derived $1$-Artin stacks of finite type over $\mathbf C$, with quasi-compact and quasi-separated diagonal. This includes all the stacks of which we will take cohomology, in particular $B\GM$ and $[\aff^1/\GM]$. We will have occasion to consider some larger, locally finite type stacks in discussing curves. One can just as well work on a larger category provided the operations below are defined and the decompositions according to virtual dimension are finite.

We let $P$ denote the class of proper quasi-smooth morphisms representable by Deligne--Mumford stacks. Note that this class is closed under composition, is stable under derived base change and contains all equivalences. We write $v_f$ for the virtual relative dimension of $f\in P$, a locally constant integer on its source. This function pulls back under base change and we have $v_{gf}=v_f+v_g\circ f$.

There is a minor nuisance in that pushforwards involve shifts. We therefore decorate our stacks by locally constant integers, the difference of the two decorations on the middle term of a correspondence being the virtual relative dimension of the right leg.

\begin{definition}\label{def:decorated} We let $\crr$ denote the category with objects $(X,n)$ where $n$ is a $\zed$-valued function on $X$.\footnote{We write $\zed$ abusively for what is really $\sqcup_{n\in\zed}\mathrm{Spec}(\mathbf{C}).$}

The space of maps $(X,n)\to (Y,m)$ is the space\footnote{Correspondences naturally form an $(\infty,2)$-category, with maps of correspondences as $2$-morphisms (see \cite{GR}); we consider only its underlying $(\infty,1)$-category, obtained by discarding the non-invertible $2$-morphisms. The 2-categorical data that do matter, such as the virtual class $f^*[2v]\Rightarrow f^!$ and the counit $f_!f^!\to\mathrm{id}$, live in the six-functor formalism $\shv(-,\mathscr C)$ of Subsection~\ref{sec:production}. The functor on correspondences records their effect on cohomology objects.}
of correspondences
\[
(X,n)\xleftarrow{f} (W,l)\xrightarrow{g} (Y,m)
\]
with $l=n\circ f$, such that $g\in P$ and $v_g=n\circ f-m\circ g$.
Composition is given by fiber product and a symmetric monoidal structure is given by declaring
\[
(X,n)\otimes (Y,m)=(X\times Y,n\circ\pi_X+m\circ\pi_Y).
\]
\end{definition}

\begin{remark}[How to think of $(X,n)$]\label{rem:Xn} The decoration records the shift in a Gysin map. Before choosing an orientation this would be a Thom twist by the relative tangent complex. An orientation reduces the twist to a shift by twice the virtual rank, which can vary between components.\end{remark}

\begin{definition}\label{def:preS}\pdfbookmark[3]{\thetheorem. Pre-S-theories}{qg.def:preS}
A \emph{pre-$S$-theory} is a lax symmetric monoidal functor
\[
 S:\crr\longrightarrow\cC
\]
together with an equivalence $S(\pt,0)[2]\simeq S(\pt,1)$. We require that the maps
\[
 S(\pt,m)\otimes S(X,n)\longrightarrow S(X,n+m)
\]
given by the lax monoidal structure be equivalences for all $(X,n)$ and all integers $m$. We also require that restriction to the summands of a finite disjoint union give an equivalence
\[
 S\Big(\coprod_i X_i,n\Big)\longrightarrow\prod_i S(X_i,n|_{X_i}),
\]
including $S(\varnothing)=0$.
\end{definition}

\begin{remark}\label{rem:shift}
For constant $n$ the point action gives
\[
 S(X,n)\simeq S(\pt,1)\otimes S(X,n-1)
 \simeq \big(S(\pt,0)\otimes S(X,n-1)\big)[2]
 \simeq S(X,n-1)[2].
\]
Iterating in either direction gives $S(X,n)\simeq S(X,0)[2n]$. For a locally constant $n$ let $X_j=n^{-1}(j)$. By the disjoint union condition we have
\[
 S(X,n)\simeq\prod_{j\in n(X)}S(X_j,0)[2j].
\]
These identifications are natural for correspondences. Indeed, adding the same integer to the decorations at both ends amounts to tensoring the correspondence with the identity of a decorated point.
\end{remark}

\subsection{Spelling things out}\label{subsec:spelling}
Here we list some consequences of Definition~\ref{def:preS} and conclude by imposing the two further conditions alluded to above. In writing a correspondence we will often write just $X$ for $(X,0)$. Likewise we write $S(X)$ for $S(X,0)$.
\begin{enumerate}
\item \emph{Pullbacks and products.}
A map $f:X\to Y$ gives the correspondence
\[
 Y\xleftarrow{f}X\xrightarrow{\idt}X,
\]
hence a map $f^*:S(Y)\to S(X)$. These correspondences compose as they should, so we have a contravariant functor on $\St$. In fact it takes values in $\mathrm{CAlg}(\cC)$, the category of commutative algebra objects of $\cC$ (Subsection~\ref{subsec:calg}, \cite[\S2.1.3, \S3.1]{HA}). Indeed the diagonal and the projection to the point make $(X,0)$ a commutative algebra object in $\crr$, functorially in $X$, and $S$ is lax symmetric monoidal. Thus the multiplication is the familiar composite
\[
 S(X)\otimes S(X)\xrightarrow{\ \boxtimes\ }S(X\times X)
     \xrightarrow{\ \Delta_X^*\ }S(X).
\]
\item \emph{Pushforwards.}
For $f:X\to Y$ in $P$ the correspondence
\[
 (X,v_f)\xleftarrow{\idt}(X,v_f)\xrightarrow{f}(Y,0)
\]
gives us a map $f_!:S(X,v_f)\to S(Y)$. In particular for constant $v_f$ we have $f_!:S(X)[2v_f]\to S(Y)$, as desired. Suppose now that we want to push forward further by $g:Y\to Z$ in $P$. We have only to give $Y$ the decoration $v_g$ and $X$ the decoration $v_f+v_g\circ f=v_{gf}$. Composing we get exactly the correspondence for $gf$. Thus for constant virtual dimensions
\[
 (gf)_!\simeq g_!\circ\big(f_![2v_g]\big).
\]
For locally constant dimensions we use Remark~\ref{rem:shift} on the corresponding open and closed substacks.
\item \emph{Base change.} Consider a cartesian square with $f\in P$
\[
\begin{tikzcd}
X' \arrow[r, "g'"] \arrow[d, "f'"']
  & X \arrow[d, "f"] \\
Y' \arrow[r, "g"']
  & Y.\end{tikzcd}
\]
Let us write down the correspondence obtained by first pushing forward by $f$ and then pulling back by $g$. By the very definition of composition it is
\[
 (X,v_f)\xleftarrow{g'}(X',v_{f'})\xrightarrow{f'}(Y',0),
\]
since $v_{f'}=v_f\circ g'$. Now this is also what we get by first pulling back by $g'$ and then pushing forward by $f'$. Hence
\[
 g^*f_!\simeq f'_!(g')^* .
\]
\item \emph{Exterior products and the projection formula.}
Naturality of the exterior product for the correspondences defining pushforward for $f,h\in P$ says that we can either take the exterior product and push forward by $f\times h$, or first push forward and then take the exterior product. The shifts of Remark~\ref{rem:shift} are understood.

Let us see what this says if we take $h=\idt_Y$ and pull back by the diagonal of $Y$. We have a fiber square
\[
\begin{tikzcd}
 X \arrow[r,"\Gamma_f"]\arrow[d,"f"'] & X\times Y\arrow[d,"f\times\idt_Y"]\\
 Y \arrow[r,"\Delta_Y"'] & Y\times Y,
\end{tikzcd}
\]
where $\Gamma_f$ is the graph of $f$. So by base change we have
\[
 f_!\Gamma_f^*\simeq\Delta_Y^*(f\times\idt_Y)_!,
\]
and, precomposing with the exterior product, we get the projection formula. To spell this out, denoting multiplication by $\mu$, we have
\[
 f_!\circ\big(\mu_X[2v_f]\big)\circ(\idt\otimes f^*)\simeq
 \mu_Y\circ(f_!\otimes\idt)
\]
as maps from $S(X)[2v_f]\otimes S(Y)$ to $S(Y)$ when $v_f$ is constant.
\end{enumerate}

To state the two further conditions we need Euler classes. Let us first introduce some notation for cohomology groups, obtained by mapping out of the unit.

\begin{definition} For $O\in\cC$ we put
\[\mathsf{H}_\cC^j(O)=\pi_0\map(\mathbf{1}_{\cC},O[j])=\pi_{-j}\operatorname{map}_{\cC}^{\mathrm{Sp}}(\mathbf{1}_{\cC},O).\]
Here $\map$ denotes the mapping space and $\operatorname{map}^{\mathrm{Sp}}$ the mapping spectrum. For a pre-$S$-theory $S$ we write
\[
 S^j(X)=\mathsf H_\cC^j(S(X)),\qquad R_S=S^*(\pt).
\]
\end{definition}

\begin{definition} Let $V$ be a vector bundle of rank $r$ on $X$ and $z:X\to V$ its zero section. Since $v_z=-r$, we can define the \emph{Euler class} of $V$ by
\[
e(V):=z^*z_!1_X\in S^{2r}(X).
\]
\end{definition}

Thus we can also think of $e(V)$ as a map $\mathbf1_{\cC}[-2r]\to S(X)$ in the homotopy category.

\begin{definition}\label{def:S}\label{def:gradedS}\pdfbookmark[3]{\thetheorem. S-theories}{qg.def:S}
We call a pre-$S$-theory $S$ an \emph{$S$-theory} if it satisfies two further conditions.
\begin{enumerate}
\item \emph{Homotopy invariance.} For a vector bundle $\pi:V\to X$ on a smooth stack $X$, we require the pullback
\[
 \pi^*:S(X)\longrightarrow S(V)
\]
to be an equivalence.
\item \emph{Projective bundle formula.} Let $V$ be a vector bundle of rank $r$ on any stack $X$, let $\pi:\mathbf P_X(V)\to X$ parametrize line bundle quotients of $V$, and put $\xi=e(\OO(1))$. We require that the maps $\xi^j\pi^*$ give an equivalence
\begin{equation}\label{eq:pbf}
 \bigoplus_{j=0}^{r-1}S(X)[-2j]\xrightarrow{\ \sim\ } S(\mathbf P_X(V)).
\end{equation}
\end{enumerate}
\end{definition}

\begin{unnumremark}[Passing to cohomology groups]\pdfbookmark[3]{Passing to cohomology groups}{qg.graded}
Let $S$ be an $S$-theory. Let us spell out what we have on passing to cohomology groups. We have a contravariant functor $S^*$ from $\St$ to graded-commutative unital rings, taking finite disjoint unions to products. Write $R_S=S^*(\pt)$. Recall that $P$ denotes the class of proper quasi-smooth maps representable by Deligne--Mumford stacks. For $f:X\to Y$ in $P$ of constant virtual relative dimension $v_f$ we have an $R_S$-linear pushforward
\[
 f_!:S^k(X)\longrightarrow S^{k-2v_f}(Y).
\]
In general we add the contributions from the open and closed loci of constant virtual dimension.

All the equivalences of maps we have just written down give equalities on cohomology groups. In particular pushforwards preserve identities and compose as they should. Given $g:Y'\to Y$, denote by $f':X\times_Y Y'\to Y'$ and $g':X\times_Y Y'\to X$ the projections from the derived fiber product. Then for $a\in S^*(X)$ and $b\in S^*(Y)$ we have
\[
 g^*f_!=f'_!(g')^*,\qquad f_!(a\,f^*b)=(f_!a)b .
\]
Indeed, for the second equality we have only to apply the formula involving the graph of $f$ to $a\boxtimes b=\pi_1^*a\,\pi_2^*b$. Similarly for $f,h\in P$ and classes on their respective sources we have
\[
 (f\times h)_!(a\boxtimes c)=f_!a\boxtimes h_!c .
\]
All these operations are natural under isomorphisms of diagrams. Finally by Definition~\ref{def:S} we have homotopy invariance for vector bundles on smooth stacks. For a vector bundle $V$ of rank $r$ on any $X$, with $\pi:\mathbf P_X(V)\to X$, we get from~\eqref{eq:pbf} an isomorphism
\[
 \bigoplus_{j=0}^{r-1}S^{k-2j}(X)\xrightarrow{\ \sim\ } S^k(\mathbf P_X(V)),
 \qquad (a_j)\longmapsto\sum_{j=0}^{r-1}\xi^j\pi^*a_j .
\]

We have been rather explicit about this as it is all we will use in Sections~\ref{sec:KJ}--\ref{sec:QS}. One can therefore start with graded rings and demand of the pullbacks and pushforwards the properties just listed. We will do precisely this for algebraic $K$-theory in Example~\ref{ex:Ktheory}.
\end{unnumremark}

\begin{example}[Ordinary cohomology and $K$-theory]\label{ex:HK} Let us spell out the Euler class in the two most familiar examples.
\begin{itemize}
\item \emph{Ordinary cohomology}, $S^*(X)=H^*(X;\mathbf Q)$ (Theorem \ref{thm:production}). Pullback and pushforward are the usual pullback and Gysin maps; for proper maps of smooth varieties $f_!$ is the classical Gysin map, and in general it is cap product with the virtual class followed by integration along the fibers. For the zero section $z$ of a line bundle $L$, $z_!1$ is the image of the Thom class after forgetting supports and $e(L)=c_1(L)$. Homotopy invariance is homotopy invariance of cohomology, and the projective bundle formula is the classical statement that $H^*(\mathbf P_X(V))$ is free over $H^*(X)$ with basis $1,\xi,\ldots,\xi^{r-1}$, $\xi=c_1(\OO(1))$.
\item \emph{$K$-theory}, $S^{2k}(X)=K_0(\prf X)\beta^{-k}$ (Example \ref{ex:Ktheory}). Let $\pi:V\to X$ be the total space of a line bundle $L$ and $z$ its zero section. The Koszul complex $[\pi^*L\dl\to\OO_V]$ represents $z_*\OO_X$. Since $v_z=-1$, we get $z_![\OO_X]=\beta^{-1}(1-[\pi^*L\dl])$ and hence $e(L)=\beta^{-1}(1-L\dl)$ as in Subsection~\ref{subsec:fgl}. Homotopy invariance holds for smooth $X$, and the projective bundle formula is the classical computation of the $K$-theory of a projective bundle: $K_0(\mathbf P_X(V))$ is free over $K_0(X)$ with basis $1,\xi,\ldots,\xi^{r-1}$.
\end{itemize}\end{example}

\subsection{Production of \texorpdfstring{$S$}{S}-theories}\label{sec:production}
We discuss here one source of examples of $S$-theories. Let us go back to \eqref{eq:pushQ}. In replacing $\mathbf Q$ by more general coefficients we have two things to take care of. We have written a shift for what is a priori a Thom twist, and we have used the forgetting supports isomorphism for our proper maps. These account respectively for the orientation and Tate-triviality conditions below.

Let $\cC$ be a presentably symmetric monoidal stable category. For an affine scheme $T$ of finite type over $\mathbf C$ we set $\shv(T,\cC)=\shv(T(\mathbf C),\cC)$, taking complex points with the analytic topology and passing to the underlying classical space in the derived case. For a stack we take the \emph{lisse extension}
\[
 \shv(X,\cC)=\lim_{(U\to X)}\shv(U,\cC),
\]
where the limit is over smooth affine charts, the transition maps being $*$-pullbacks. For $p:X\to\pt$ put $\mathbf1_X=p^*\mathbf1$, where $\mathbf1$ is the unit of $\cC$. We write
\[
 C^*(X,\cC)=p_*\mathbf1_X,\quad C_c^*(X,\cC)=p_!\mathbf1_X,\quad
 C_*^{BM}(X,\cC)=p_*p^!\mathbf1,\quad C_*(X,\cC)=p_!p^!\mathbf1
\]
for the four objects of Subsection~\ref{subsec:sixfunctors}.

\begin{remark} Note that $\shv(X,\cC)$ is insensitive to the derived structure on $X$. The virtual fundamental class of a quasi-smooth morphism $f:X\to Y$, however, does depend on the derived structure. Before choosing an orientation it takes the form
\[
 f^*(-)\otimes J_X(\vT_f)\longrightarrow f^!(-),
\]
where $\vT_f=\mathbb L_f^\vee$ and $J_X$ is the Thom construction recalled below.
\end{remark}

We use the six operations of Volpe \cite{Volpe} and Khan's lisse extension \cite[\S7.1.2 and Corollary~7.1.4]{KhanLisse}. To allow the above coefficients, tensor the Betti formalism for spectra on algebraic spaces with $\cC$. On a chart $T$ this gives $\shv(T,\mathbf{Sp})\otimes\cC\simeq\shv(T,\cC)$ with the usual $f^*,f_!$ \cite[Corollaries~5.16 and~6.7]{Volpe}. The adjunctions $f_\sharp\dashv f^*$ for smooth $f$ and $f^*\dashv f_*$ for proper $f$ are preserved since both functors in each pair preserve colimits. For \'etale descent we pass to the left adjoints of pullback in the \v{C}ech diagram. The descent limit becomes a colimit in presentable categories with colimit-preserving functors. Tensoring with $\cC$ preserves this colimit.

\begin{remark}
We briefly indicate why Khan's hypotheses \cite[Definition~3.15]{KhanWeaves}, \cite[\S2]{KhanVFC} are satisfied. Localization is the usual exact triangle and Nisnevich descent follows from \'etale descent. For a vector bundle $\pi$ we need the unit $A\to\pi_*\pi^*A$ to be an equivalence. By smooth base change we may work on a chart where $\pi$ is projection with fiber $\mathbf C^r$. Then $\pi^!\simeq\pi^*[2r]$ \cite[Proposition~6.21]{Volpe} and the counit
\[
 \pi_!(\pi^*A[2r])\simeq A\otimes C_c^*(\mathbf C^r,\cC)[2r]\longrightarrow A
\]
is an equivalence by integration. Thus $\pi^*$ is fully faithful.
\end{remark}

\begin{example} For a smooth complex algebraic group $G$ of finite type and $\cC=\Mod(\zed)$ we have
\[
 \shv(BG,\cC)\simeq\Mod_{C_*(G,\cC)}(\cC).
\]
Indeed for the atlas $q:\pt\to BG$, $q^!\simeq q^*[2\dim G]$ is conservative and preserves colimits. Apply monadicity \cite[\S4.7.3]{HA} to $q_!\dashv q^!$, observing that $\pt\times_{BG}\pt\simeq G$ identifies the monad with tensoring by chains on $G$ with the Pontryagin product. So, taking $G=\GM$ and rational coefficients, we get $\shv(B\GM,\mathbf Q)\simeq\Mod(\mathbf Q[e]/e^2)$, with $e$ of homological degree one. This is quite different from $\shv(\mathbf{CP}^\infty,\mathbf Q)$. On the stack $B\GM$ all sheaves are locally constant.
\end{example}

\subsubsection{Thom objects}\label{subsubsec:thom}
Let $\pi:E\to X$ be a vector bundle with zero section $z$. The Thom object
$\tau_E=z^*\pi^!\mathbf1_X$ is the family of spheres of Subsection~\ref{subsec:fgl}, with coefficients in $\mathbf1$. Indeed for a vector space $V$, compactly supported cochains are dual to $S^V\otimes\mathbf1$, where $S^V$ is the one-point compactification. Verdier duality gives the assertion, equivariantly under changes of frame. Direct sums correspond to smash products, and for an exact sequence one can choose a topological splitting locally, the space of choices being contractible.

We extend $E\mapsto\tau_E$ to the $K$-theory space of perfect complexes by taking for $J_X$ the composite
\begin{equation}\label{eq:Jtop}
\begin{split}
 K(\prf X)&\longrightarrow\map(X^{\an},\Omega^\infty ku)\\
 &\xrightarrow{\ \Omega^\infty j\ }\map(X^{\an},\Pic(\cC))
 \longrightarrow\Pic(\shv(X,\cC)),
\end{split}
\end{equation}
where $X^{\an}$ denotes the homotopy type of the analytification. The first map takes a complex to its topological class. On affine charts we restrict to the classical truncation and use the unit of realization for connective algebraic $K$-theory, whose realization is $ku$ \cite{Blanc}. These maps agree under pullback. Next, $j:ku\to\pic(\mathbf S)\to\pic(\cC)$ is the topological $J$-homomorphism followed by extension of coefficients. Here $\pic$ denotes the connective spectrum corresponding to the space $\Pic$ of invertible objects. The last arrow forms the associated locally constant sheaf.

There is a small difference in conventions. Khan's $\mathbf V_X(E)$ parametrizes cosections of $E$ \cite[\S1.2]{KhanVFC}, so that $\mathbf1_X\langle E\rangle\simeq J_X(E^\vee)$. The same identification holds for perfect complexes \cite[Proposition~2.63 and Remark~2.65]{KhanWeaves}. Indeed, on a classical affine scheme exact sequences of vector bundles split, so we can pass to the group completion under direct sum. We then use invariance of Betti sheaves under truncation and descent of the twists.

\begin{definition}\label{def:orientation} An \emph{orientation} of $\cC$ is a coherent choice of equivalences
\[
 o_E:J_X(E)\xrightarrow{\sim}\mathbf1_X[2r_E]
\]
for perfect complexes $E$ of virtual rank $r_E$, compatible with pullbacks and fiber sequences. More precisely, we ask for a symmetric monoidal functor $s:\zed\to\Pic(\cC)$, with $\zed$ discrete and $s(1)\simeq\mathbf1[2]$, and an equivalence $J_X\simeq s\circ\rk_X$ of maps of grouplike $E_\infty$ spaces, natural in $X$. We pull $s(r)$ back to each locus of rank $r$.
\end{definition}

\begin{lemma}\label{lem:orientation} Let $\mathscr D$ be either $\mathbf{Sp}$ or the category $\mathbf{Sp}_{K(n)}$ of $K(n)$-local spectra, let $A$ be a commutative algebra in $\mathscr D$, and let $\cC=\Mod_A(\mathscr D)$. Then an \emph{$E_\infty$ complex orientation} of $A$, that is, a map of $E_\infty$-rings $MU\to A$, determines an orientation of $\cC$.\end{lemma}

\begin{proof} By \eqref{eq:Jtop} it suffices to factor $j$ through the rank map in the cofiber sequence
\[
 ku\langle 2\rangle\longrightarrow ku\xrightarrow{\ \rk\ }H\zed.
\]
On infinite loop spaces the restriction of $j$ to the fiber is $BU\to BGL_1(\mathbf S)\to BGL_1(A)$. The Thom spectrum of the first map is $MU$. By the universal property of Thom spectra \cite{ABGHR,ACB,HLaw}, the given orientation nullhomotopes this composite as a map of infinite loop spaces. Thus $j$ factors through a map $s:H\zed\to\pic(\cC)$, and $s(1)=j(1)$ is the Thom object of a trivial complex line, namely $\mathbf1[2]$.
\end{proof}

\subsubsection{Forgetting supports and Tate-triviality}
So far we have $f_!\simeq f_*$ for representable proper maps. We will need this when $f$ is representable by proper Deligne--Mumford stacks.

\begin{definition} We say that $f:X\to Y$ is \emph{separated} if its diagonal $\Delta_f:X\to X\times_Y X$ is representable and proper.\end{definition}

\begin{remark} For instance, $BG\to\pt$ is separated for $G$ finite, since its diagonal is finite \'etale.\end{remark}

\begin{definition}\label{def:supports} For $f$ separated, let $\pi_i:X\times_Y X\to X$ be the projections. The \emph{forgetting supports} map $\phi_f:f_!\to f_*$ is adjoint to
\[
 f^*f_!\simeq(\pi_1)_!\pi_2^*
 \longrightarrow(\pi_1)_!(\Delta_f)_*\Delta_f^*\pi_2^*\simeq\idt,
\]
where we use the unit for $\Delta_f$, then $(\Delta_f)_*\simeq(\Delta_f)_!$ and $\pi_i\Delta_f\simeq\idt$.
\end{definition}

\begin{definition}\label{def:tate} We say that $\cC$ is Tate-trivial if for any finite group $G$, with $p:BG\to \pt$ the projection, the forgetting supports map $p_!\to p_*$ is an equivalence. \end{definition}

\begin{remark} Under $\shv(BG,\cC)\simeq\operatorname{Fun}(BG,\cC)$ this is just the norm $V_{hG}\to V^{hG}$ of Subsection~\ref{subsec:tate}. Indeed for the diagonal of $p$ we have used the identification of finite sums with finite products on the fibers, as in \cite[Construction~4.1.8]{HL}.\end{remark}

\begin{remark}\label{rem:Tateconn} For an ordinary commutative ring $k$, $\Mod(k)$ is Tate-trivial if and only if $k$ is a $\mathbf Q$-algebra. Indeed, for $C_p$ acting trivially on $k$ the norm on $\pi_0$ is multiplication by $p$. Conversely one can average over any finite group. For a connective $E_\infty$-ring $k$ apply the same test to the $k$-module $H\pi_0 k$. In particular $\Mod_{MU}$ is not Tate-trivial.\end{remark}

\begin{lemma}\label{lem:forget}\pdfbookmark[3]{\thetheorem. Forgetting supports}{qg.lem:forget} Let $\cC$ be Tate-trivial. For every proper $f:X\to Y$ representable by Deligne--Mumford stacks, the map $\phi_f:f_!\to f_*$ is an equivalence. \end{lemma}

\begin{proof}
We first record two compatibilities of $\phi_f$. If the square on the left is cartesian,
\[
\begin{tikzcd}
 X'\arrow[r,"a"]\arrow[d,"f'"'] & X\arrow[d,"f"]\\
 Y'\arrow[r,"b"'] & Y
\end{tikzcd}
\qquad
\begin{tikzcd}
 b^*f_!\arrow[r,"b^*\phi_f"]\arrow[d,"\sim"'] & b^*f_*\arrow[d]\\
 f'_!a^*\arrow[r,"\phi_{f'}"'] & f'_*a^*
\end{tikzcd}
\]
then the square on the right commutes. Indeed, after adjunction both composites are obtained by pulling back the unit for the diagonal, which is proper and representable. Similarly, for composable maps $f,g$ we have
\[
 \phi_{gf}\simeq(g_*\phi_f)\circ(\phi_g f_!),
\]
since the diagonal of $gf$ factors as the diagonal of $f$ followed by a base change of the diagonal of $g$.

By smooth base change and descent we may work over an affine chart of $Y$ and pass to classical truncations. Factor $f$ through the coarse moduli space of $X$. The second map is proper representable, so it remains to treat the coarse moduli map. \'Etale locally on the coarse space we have
\[
 U\xrightarrow{e}[U/G]\xrightarrow{p}V=U/G
\]
with $G$ finite and $q=pe$ finite \cite[Theorem~3.2]{AOV}. The atlas $e$ is finite \'etale.

Descent gives $p_*A\simeq(q_*e^*A)^{hG}$. Tate-triviality passes to sheaves on $V$. Indeed, homotopy fixed points are computed in presheaves, where the norm is an equivalence objectwise, so the presheaf of homotopy orbits is already a sheaf. Thus $(-)^{hG}$ preserves colimits, and so does $p_*$ since $q_*\simeq q_!$.

It remains to check the particular map $\phi_p$. On $e_!D$ this follows from the composition formula since $\phi_e$ and $\phi_{pe}$ are equivalences. Now every $A$ is the realization of the resolution with terms $(e_!e^*)^{k+1}A$. Indeed, $e^*$ is conservative and preserves realizations, and after applying $e^*$ the resolution splits by the unit of $e_!\dashv e^*=e^!$. Both $p_!$ and $p_*$ preserve this realization.
\end{proof}

\subsubsection{The construction on cochains}
We state the result on cochains. We give the argument for the properties of $S^*$ listed after Definition~\ref{def:S}, omitting the higher coherences.

\begin{theorem}\label{thm:production}\pdfbookmark[3]{\thetheorem. Betti cochains}{qg.thm:production}
Let $\cC$ be oriented and Tate-trivial in the sense of Definitions~\ref{def:orientation} and~\ref{def:tate}. Then the assignment
\[
 (X,n)\longmapsto C^*(X,\cC)[2n]
\]
defines an $S$-theory with values in $\cC$.
\end{theorem}

\begin{proof}[Sketch of proof]
We take the usual pullbacks and exterior products on cochains. As in Remark~\ref{rem:shift}, we take the shift separately on each locus where $n$ is constant.

Let $f:X\to Y$ be in $P$, of virtual relative dimension $v$. As in ordinary cohomology we use Khan's bivariant fundamental class \cite[Constructions~3.4 and~3.6, Remark~3.8]{KhanVFC}. One specializes the unit of $Y$ to the normal stack $N_{X/Y}$ and applies the inverse Thom isomorphism for $N_{X/Y}\to X$. Since $\mathbf1_X\langle\mathbb L_f\rangle\simeq J_X(\vT_f)$, this gives the second arrow in
\[
 \alpha_f:\mathbf1_X[2v]\xrightarrow{\ o_{\vT_f}^{-1}\ }
 J_X(\vT_f)\longrightarrow f^!\mathbf1_Y .
\]
The first arrow is supplied by the orientation.

Write $t_f:f_!(\mathbf1_X[2v])\to\mathbf1_Y$ for the adjoint of $\alpha_f$. Just as in \eqref{eq:pushQ}, the pushforward is obtained by taking sections over $Y$ of
\begin{equation}\label{eq:pushC}
 f_*(\mathbf1_X[2v])\xrightarrow{\ \phi_f^{-1}\ }
 f_!(\mathbf1_X[2v])\xrightarrow{\ t_f\ }\mathbf1_Y.
\end{equation}
It is here that we use Tate-triviality (Lemma~\ref{lem:forget}). To a correspondence we associate pullback along the left leg followed by this pushforward along the right leg, with the shift prescribed by the decoration of the target.

For $X\xrightarrow{f}Y\xrightarrow{g}Z$, say of constant virtual dimensions, functoriality of fundamental classes \cite[Theorem~3.12]{KhanVFC} gives
\[
 t_{gf}\simeq t_g\circ g_!\big(t_f[2v_g]\big),
\]
since the orientation respects the tangent triangle for $gf$. Together with the formula for $\phi_{gf}$ this proves functoriality of the pushforward. The identity has the unit fundamental class.

In the cartesian square of Lemma~\ref{lem:forget}, $b^*t_f$ identifies with $t_{f'}$ by \cite[Theorem~3.13]{KhanVFC}. In the comparison square the map $b^*f_*\to f'_*a^*$ is an equivalence since the other three arrows are. Thus both arrows of \eqref{eq:pushC} commute with base change.

For the projection formula, represent a class on $Y$ by $\mathbf1_Y\to\mathbf1_Y[k]$. Multiplication by its pullback commutes with $\phi_f$ by naturality and with the trace by the sheaf projection formula. Compatibility with exterior products follows by factoring $f\times g$ as $(\idt\times g)\circ(f\times\idt)$ and applying base change and projection. Disjoint unions give products by descent, and tensoring with the value at $(\pt,1)$ gives the shift by two.

Homotopy invariance follows by taking sections of $\mathbf1_X\simeq\pi_*\pi^*\mathbf1_X$ for a vector bundle $\pi$. For the projective bundle $\pi:\mathbf P_X(V)\to X$ of a rank $r$ bundle, put $\xi=e(\OO(1))$. Consider the map
\[
 \bigoplus_{j=0}^{r-1}\mathbf1_X[-2j]\longrightarrow
             \pi_*\mathbf1_{\mathbf P_X(V)}
\]
adjoint to the powers of $\xi$. To see that this is an equivalence it suffices, by local triviality and proper base change, to treat projective space over a point.

By homotopy invariance the zero section and a section cutting out a hyperplane give the same pullback. Hence $\xi$ is the class of a hyperplane. On $\mathbf P^j$, intersect $j$ transverse hyperplanes in a point outside $\mathbf P^{j-1}$. By base change and projection the class of this point is $\xi^j$. Keeping track of the support gives a map
\[
 \mathbf1[-2j]\longrightarrow C_c^*(\mathbf C^j,\cC),
\]
the target being the fiber of restriction to $\mathbf P^{j-1}$. This map is an equivalence, since integration identifies it with the identity by smooth purity and functoriality for the point followed by the projection. Induction from $\mathbf P^0$ proves the assertion. Taking sections gives \eqref{eq:pbf}.
\end{proof}

\begin{example}\label{ex:Morava}\pdfbookmark[3]{\thetheorem. Rational and chromatic coefficients}{qg.ex:Morava} For $A=H\mathbf Q$ the space of $E_\infty$ complex orientations is contractible, since $ku\langle2\rangle$ is $1$-connected and $bgl_1(H\mathbf Q)=\Sigma H(\mathbf Q^\times)$. Thus Lemma~\ref{lem:orientation} gives the canonical orientation of $\Mod(\mathbf Q)$, and the construction recovers ordinary rational cohomology.

Let $K(n)$ be Morava $K$-theory at a prime $p$ and $E$ a $K(n)$-local $E_\infty$-ring equipped with an $E_\infty$ complex orientation $MU\to E$. As recalled in Subsection~\ref{subsec:tate}, $\cC=\Mod_E(\mathbf{Sp}_{K(n)})$ is Tate-trivial \cite{GS,HS,HL}. By Lemma~\ref{lem:orientation} it is oriented, so we obtain an $S$-theory $S_E$.

Lubin--Tate theories attached to algebraically closed fields admit $E_\infty$ complex orientations at every height by work of Burklund--Schlank--Yuan \cite{BSY}. At heights at most $2$, Senger shows that a complex orientation of a Landweber exact $E_\infty$-ring with homotopy concentrated in even degrees lifts uniquely up to homotopy to an $E_\infty$ complex orientation if it satisfies Ando's criterion \cite[Theorem~1.4]{Senger}. For a Lubin--Tate theory $E(k,\Gamma)$ of height at most $2$ whose residue field $k$ is algebraic over $\mathbf F_p$, it follows that every complex orientation of the associated $2$-periodic Morava $K$-theory lifts, uniquely up to homotopy, to an $E_\infty$ complex orientation of $E(k,\Gamma)$ \cite[Corollary~1.5]{Senger}.
\end{example}

\begin{example}[Periodized algebraic $K$-theory]\label{ex:Ktheory}\pdfbookmark[3]{\thetheorem. Periodized algebraic K-theory}{qg.ex:Ktheory}
Here we proceed directly at the level of graded groups. As in Example~\ref{ex:HK} put
\[
 S^*(X)=K_0(\prf X)[\beta^{\pm1}],\qquad |\beta|=-2.
\]
We use derived pullback and tensor product. For $f:X\to Y$ in $P$ of constant virtual relative dimension we set
\[
 f_!(x\beta^m)=(Rf_*x)\,\beta^{m+v_f}.
\]
and in general sum over the dimension loci.

After affine base change on $Y$ the source is a quasi-compact quasi-separated derived Deligne--Mumford stack with finite stabilizers in characteristic zero. Thus $f$ has universally finite cohomological dimension \cite[Example~1.25]{KhanK}. Since $f$ is also proper and quasi-smooth, $Rf_*$ preserves perfect complexes \cite[Propositions~1.30--1.31]{KhanK}. Functoriality, derived base change and the projection formula pass to $K_0$ \cite[Theorem~1.20 and Propositions~2.7--2.8]{KhanK}.

For smooth $X$, homotopy invariance follows by identifying $K$-theory with $G$-theory \cite[Theorem~3.5 and Corollary~3.18]{KhanK}. In the projective bundle formula \cite[Theorem~2.10]{KhanK} the change from powers of $\OO(-1)$ to powers of $1-\OO(-1)$ is triangular with invertible diagonal. The relation with the virtual structure sheaf is recalled after Theorem~\ref{thm:main}.
\end{example}

\section{Inclusion--exclusion classes}\label{sec:KJ}

Now fix an $S$-theory $S$. As explained above, for the purposes of this and the next three sections we can just as well start with $S^*$ as in the remark following Definition~\ref{def:S}.

We introduce certain universal classes $K_I(L_1,\ldots,L_r)\in S^{2-2r}(X)$, $r=|I|$, depending on a collection of line bundles $L_i\in\mathrm{Pic}(X)$.\footnote{We use very little of the functoriality here. The only pushforwards we need for this construction are those along zero sections, which are representable.} When $I=\{1,\ldots,r\}$ we will write simply $K_r$.

\begin{lemma}\label{lem:KJ} Let $X$ be a stack and $\{L_i\}_{i\in I}$ a finite collection of line bundles on $X$. Then there are natural classes $K_J(\{L_j\})=K^X_J(\{L_j\}_{j\in J})\in S^{2-2|J|}(X)$, for $\emptyset\neq J\subseteq I$, so that we have
\begin{equation}\label{eq:KJ}
e\Big(\bigotimes_{i\in I} L_i\Big)=\sum_{\emptyset\neq J\subseteq I} K_J(\{L_j\})\prod_{j\in J} e(L_j).
\end{equation}
\end{lemma}

\begin{proof}
Recall our convention that $\mathbf P_X(V)$ parametrizes line bundle quotients of $V$. For each $i\in I$, put $P_i=\mathbf P_X(\OO_X\oplus L_i),$ and consider the fiber product of the $P_i$:
\[
\pi_I:P_I:=\prod_{i\in I,X}P_i\longrightarrow X.
\]
We denote by $\mathrm{pr}_j$ the projection onto the $j$th factor and write
\[
M_j=\mathrm{pr}_j^*\OO(1),\qquad \xi_j=e(M_j).
\]
Iterating the projective bundle formula on cohomology groups gives a \emph{unique} expansion
\begin{equation}\label{eq:KJexpansion}
e\Big(\bigotimes_{i\in I}M_i\Big)
=\sum_{J\subseteq I}\pi_I^*a_{I,J}\prod_{j\in J}\xi_j,\qquad a_{I,J}\in S^{2-2|J|}(X),
\end{equation}
and we define $K_I(\{L_i\}_{i\in I}):=a_{I,I}.$ Each $P_i$ has two sections
\[
s_0:X\to P_i,\qquad s_\infty:X\to P_i
\]
corresponding to the quotient lines $\OO_X$ and $L_i$ respectively, and we have\footnote{We suppress pullbacks of line bundles along the projections.}
\[
s_0^*\OO(1)=\OO,\qquad s_\infty^*\OO(1)=L_i.
\]
For $J\subseteq I$ we will define a map $s_J:P_J\longrightarrow P_I$ of spaces over $X$. By definition such amounts to a collection of maps (over $X$) $P_J\to P_i$. Now if $i\in J$ we take the projection onto the $i$th factor and if $i\notin J$ we take the composition
\[
P_J\to X\xrightarrow{s_0} P_i.
\]
In particular observe that $s_0^*\OO(1)=\OO$ implies that for $i\in J$, $M_i$ pulls back to $M_i$, and for $i\notin J$ it pulls back to $\OO$. Pulling back \eqref{eq:KJexpansion} along $s_J$ and noting that $\otimes_{i\in I}M_i$ pulls back to $\otimes_{j\in J} M_j$, we deduce by naturality that
\[
e\Big(\bigotimes_{j\in J}M_j\Big)=\sum_{A\subseteq J}\pi_J^*a_{I,A}\prod_{a\in A}\xi_a.
\]
Uniqueness in the projective bundle formula therefore implies
\[
a_{I,J}=a_{J,J}=K_J(\{L_j\}_{j\in J})
\]
for nonempty $J$. Taking all the first sections shows that $a_{I,\emptyset}=e(\OO_X)=0$.\footnote{The vanishing of $e(\OO_X)$ follows from base change, which shows that $e(\OO_X)$ is pulled back from $e(\OO_{\pt})$, together with homotopy invariance on the smooth stack $\pt$: the zero section of $\aff^1\to\pt$ induces the same pullback as the section $1$. Its intersection with the zero section is empty, so base change and $S^*(\varnothing)=0$ give the vanishing.}

Finally, take the second section in every coordinate, obtaining $s:X\to P_I$. Since $s^*M_i=L_i$, pulling back the original expansion gives \eqref{eq:KJ}.
\end{proof}

\begin{remark} From the construction it is clear that these classes are compatible with pullbacks. To wit, if $f:X\to Y$ is a map and $\{L_i\}$ some line bundles on $Y$, then we have
\[
f^*K^Y_I(\{L_i\})=K_I^X(\{f^*L_i\}).
\]
Uniqueness in \eqref{eq:KJexpansion} also gives invariance under simultaneous relabelling of the indices and the lines. For example, $K_{\{i\}}(L_i)=1$, and in ordinary (rational) cohomology $K_J=0$ for $|J|\geq2$, while in $2$-periodic $K$-theory, where $e(L)=1-L\dl$ up to the Bott periodicity factor $\beta$, one has $K_J=(-1)^{|J|-1}\beta^{|J|-1}$. \end{remark}

\begin{example}[The classes $K_J$ for a formal group law]\label{ex:KJ} Assume the formal group law and substitution hypotheses of (H1) in Appendix~\ref{app:coordinates}, with $F(u,v)=u+v+\sum_{i,j\geq1}c_{ij}u^iv^j$. Then $K_J(\{L_j\})=\Theta_J(e(L_j):j\in J)$, where $\Theta_J$ is obtained by taking the part of the iterated formal sum $F(\cdots F(F(x_1,x_2),x_3)\cdots)$ involving all of the variables and dividing by their product (Lemma \ref{lem:KJTheta}). Explicitly, with $\ell_j=e(L_j)$ and $c_{12}=c_{21}$,
\[
K_{\{1,2\}}(L_1,L_2)=c_{11}+c_{12}(\ell_1+\ell_2)+\cdots,\qquad K_{\{1,2,3\}}(L_1,L_2,L_3)=c_{11}^2+2c_{12}+\cdots,
\]
where the dots denote terms of positive degree in the $\ell_j$. In particular, all $K_J$ are constant precisely when $F(u,v)=u+v+cuv$ for a constant $c$, that is, for the additive and multiplicative formal group laws; then $K_J=c^{|J|-1}$. In ordinary cohomology, $c_{ij}=0$ and $K_J=0$ for $|J|\geq2$. The multiplicative formula applies in algebraic $K$-theory directly by the finite expansion of $1-\prod_j M_j^\vee$. Here $F(u,v)=u+v-\beta uv$ and $K_J=(-\beta)^{|J|-1}$. For the formal group law $F(u,v)=\dfrac{u+v-\mu_1uv}{1+\mu_2uv}$ one finds
\[
K_{\{1,2\}}(L_1,L_2)=-\frac{\mu_1+\mu_2(\ell_1+\ell_2)}{1+\mu_2\ell_1\ell_2},
\]
which can depend on the lines. Subsection~\ref{subsec:examples} exhibits a nonconstant term surviving pushforward.\end{example}

Let us see what the classes $K_J$ have to do with divisors. Recall that we are working throughout in the derived setting, so that the appropriate notion of divisor is the following one of Khan--Rydh \cite{KR}.

\begin{definition}\label{def:divisor} Let $X$ be a stack. A \emph{virtual Cartier divisor} $D$ on $X$ is given by a line bundle $\OO_X(D)$ on $X$ and a section $\sigma_D$ of it; we also write $D$ for the derived zero locus of $\sigma_D$, with inclusion $\iota_D:D\to X$, which is a quasi-smooth closed immersion of virtual codimension one. Given virtual Cartier divisors $D_i$, $i\in I$, their \emph{sum} $D=\sum_iD_i$ is the virtual Cartier divisor given by $\OO_X(D)=\bigotimes_i\OO_X(D_i)$ and $\sigma_D=\bigotimes_i\sigma_{D_i}$. For $\emptyset\neq J\subseteq I$ we write
\[
D_J:=D_{j_1}\times_XD_{j_2}\times_X\cdots\times_XD_{j_k}\qquad(J=\{j_1,\ldots,j_k\})
\]
for the derived intersection, with inclusion $\iota_J:D_J\to X$. It is the derived zero locus of $(\sigma_{D_j})_{j\in J}$. For $j\in J$, the inclusion $D_J\to D_{J\setminus\{j\}}$ (with $D_\emptyset:=X$) is the zero locus of the restriction of $\sigma_{D_j}$, and its normal bundle is $N_{D_J/D_{J\setminus\{j\}}}=\iota_J^*\OO_X(D_j)$.\end{definition}

If $X$ is smooth and classical and the $D_i$ are smooth divisors meeting transversally, all these derived zero loci are classical, and we recover a simple normal crossings divisor and its strata. In general no transversality is needed for the following statement: the geometric content lies in identifying $D$ and the $D_J$, which for moduli spaces of stable maps is done in Subsection \ref{subsec:boundary}.

\begin{corollary}\label{push form} Let $D=\sum_{i\in I}D_i$ be a sum of virtual Cartier divisors on a stack $X$. Then
\begin{equation}\label{eq:pushform}
(\iota_D)_!1=\sum_{\emptyset\neq J\subseteq I}(\iota_J)_!K_J(\{N_{D_J/D_{J\setminus\{j\}}}\}_{j\in J}).
\end{equation}
\end{corollary}

\begin{proof} First, for any virtual Cartier divisor $D$ we have $e(\OO_X(D))=(\iota_D)_!1$. Indeed, the pair $(\OO_X(D),\sigma_D)$ is classified by a map $\varphi:X\to[\aff^1/\GM]$, under which $D$ is the base change of the closed point $\iota_0:B\GM\to[\aff^1/\GM]$, the universal virtual Cartier divisor \cite{KR}. By base change $(\iota_D)_!1=\varphi^*(\iota_0)_!1$. On the smooth stack $[\aff^1/\GM]$, which is the total space of the universal line bundle $U$ over $B\GM$ with zero section $\iota_0$, homotopy invariance gives $(\iota_0)_!1=p^*\iota_0^*(\iota_0)_!1=p^*e(U)$, where $p:[\aff^1/\GM]\to B\GM$ is the projection. Since $p\circ\varphi$ classifies $\OO_X(D)$, we obtain $(\iota_D)_!1=e(\OO_X(D))$.

Second, for $J\subseteq I$ we have $\prod_{j\in J}(\iota_{D_j})_!1=(\iota_J)_!1$. This follows from the exterior-product formula and base change along the diagonal, since $D_J$ is the base change of $\prod_{j\in J}D_j\to X^J$ along the diagonal $X\to X^J$.

Now Lemma \ref{lem:KJ} gives
\begin{align*}
(\iota_D)_!1=e\Big(\bigotimes_i\OO_X(D_i)\Big)&=\sum_JK_J(\{\OO_X(D_j)\})\prod_{j\in J} (\iota_{D_j})_!1\\
&=\sum_JK_J(\{\OO_X(D_j)\})(\iota_J)_!1\\
&=\sum_J(\iota_J)_!\iota_J^*K_J(\{\OO_X(D_j)\}),
\end{align*}
using the projection formula in the last step. It remains to use naturality of the classes $K_J$ together with $\iota_J^*\OO_X(D_j)=N_{D_J/D_{J\setminus\{j\}}}$.
\end{proof}

\begin{example}[Inclusion--exclusion]\label{ex:inclexcl} In ordinary cohomology only the terms with $|J|=1$ survive in \eqref{eq:pushform}, and the corollary says $[D]=\sum_i[D_i]$. In $K$-theory, with the Bott element suppressed, $e(\OO_X(D_i))=1-[\OO_X(-D_i)]=[\OO_{D_i}]$ and $K_J=(-1)^{|J|-1}$, so the corollary becomes the classical inclusion--exclusion formula
\[
[\OO_D]=\sum_i[\OO_{D_i}]-\sum_{i<j}[\OO_{D_i\cap D_j}]+\sum_{i<j<k}[\OO_{D_i\cap D_j\cap D_k}]-\cdots.
\]
For a general $S$-theory the coefficients $K_J$ are classes rather than signs, and they depend on the normal bundles of the strata. This is the mechanism by which the formal group law enters the WDVV equation.\end{example}

\section{Stable maps and chains}\label{sec:chains}

\subsection{Stable map spaces}\label{subsec:stablemaps} Let $X$ be a smooth projective variety and let $d\in H_2(X;\zed)$ be a \emph{degree}. Denote by $M_n(d)$ the space of $n$-pointed genus $0$ stable maps into $X$ of class $d$. It is empty unless $d$ is effective. We suppress the target since we will have only one name for it, namely $X$. We have evaluation maps $\ev_i:M_n(d)\to X$ at the $i$th marking.

For the reader unfamiliar with stable maps, recall that in genus zero an $n$-pointed stable map consists of a connected nodal curve $C$ of arithmetic genus $0$, so a tree of $\mathbf P^1$'s, with $n$ distinct smooth markings, and a map $f:C\to X$ with $f_*[C]=d$. We demand that each component contracted by $f$ carry at least three special points (markings or nodes). Automorphism groups are then finite. The stack $M_n(d)$ is proper Deligne--Mumford \cite{KM,FP}, in general singular and of the wrong dimension. Its \emph{expected} or \emph{virtual} dimension is
\[
\mathrm{vdim}\,M_n(d)=\dim X+\int_dc_1(T_X)+n-3,
\]
and classically one uses a perfect obstruction theory to construct a virtual fundamental class of this dimension \cite{BF,Behrend,LT}. Here the obstruction theory comes with the derived enhancement of $M_n(d)$, which is \emph{quasi-smooth}, i.e.\ locally the derived vanishing locus of finitely many equations on a smooth space. Thus we can use the virtual class of Subsection~\ref{subsec:sixfunctors}.

To be precise, let $\pM_{0,n}$ be the stack of $n$-pointed prestable curves of genus $0$, a smooth Artin stack \cite{Behrend} with universal curve $\mathcal C\to\pM_{0,n}$. Following Sch\"urg--To\"en--Vezzosi \cite[\S4.1]{STV} we take for $M_n(d)$ the open substack of the derived mapping stack $\mathbf{Map}_{\pM_{0,n}}(\mathcal C,X\times\pM_{0,n})$ consisting of stable maps of class $d$. Its classical truncation is the usual stack $\overline{M}_{0,n}(X,d)$ of stable maps, its relative tangent complex over $\pM_{0,n}$ at $f:C\to X$ is $R\Gamma(C,f^*T_X)$ and we get the standard obstruction theory \cite{Behrend,BF}.

In degree zero the underlying pointed curve must itself be stable. Thus $M_n(0)=\varnothing$ for $n\leq2$ and $M_3(0)=X$.

Our fully derived convention applies in particular to the fiber products over $X$. A point of $M_3(d_0)\times_XM_2(d_1)$ for instance is a pair of stable maps with the third marking of the first and the first marking of the second having the same image. Gluing the curves at these points we get a stable map with one more node. The derived fiber product has precisely the virtual dimension required for compatibility with virtual classes.

There are natural line bundles $L_i$ on $M_n(d)$, whose fiber at a stable map is the cotangent space to the underlying prestable curve at the $i$th marked point. At times we will package $(\ev_i,L_i)$ as a map
\[
J_i:=\ev_i\times L_i:M_n(d)\to X\times B\GM,
\]
where we have written $L_i$ also for the map to $B\GM$ that it classifies. When referring to a point of $M_n(d)$ we shall sometimes refer to the last marked point as $+$ and the first as $-$. Alternatively we might call them \emph{outgoing} and \emph{ingoing}.

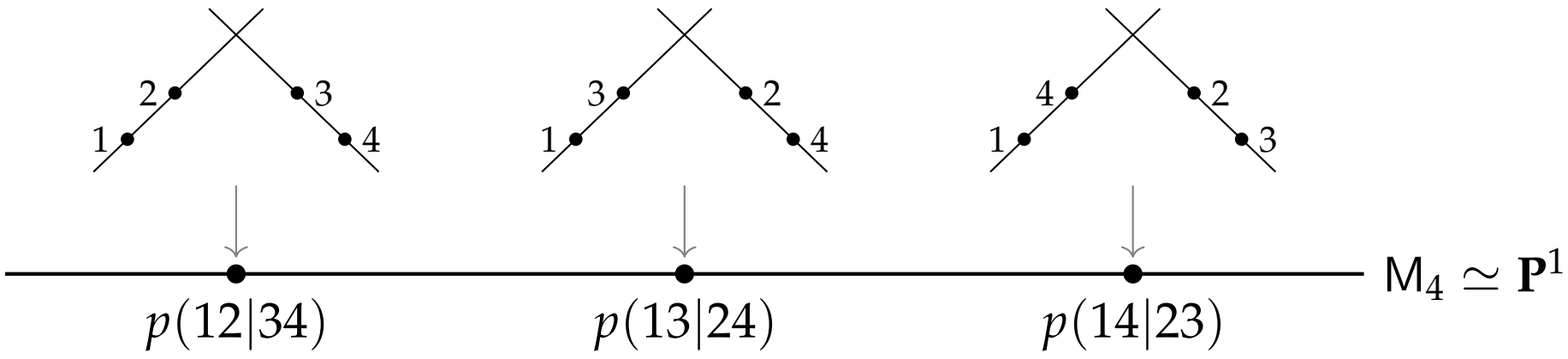
\begin{figure}[ht]
\centering
\begin{tikzpicture}[scale=1.05]
\draw[thick] (0,0) -- (10,0) node[right] {$\mathsf M_4\simeq\mathbf P^1$};
\foreach \x/\a/\b/\c/\d in {1.7/1/2/3/4, 5/1/3/2/4, 8.3/1/4/2/3}{
  \fill (\x,0) circle (2pt);
  \draw (\x-1.05,0.75) -- (\x+0.2,1.95);
  \draw (\x-0.2,1.95) -- (\x+1.05,0.75);
  \fill (\x-0.8,0.99) circle (1.4pt) node[left] {\scriptsize $\a$};
  \fill (\x-0.45,1.33) circle (1.4pt) node[left] {\scriptsize $\b$};
  \fill (\x+0.45,1.33) circle (1.4pt) node[right] {\scriptsize $\c$};
  \fill (\x+0.8,0.99) circle (1.4pt) node[right] {\scriptsize $\d$};
  \draw[->,gray] (\x,0.65) -- (\x,0.12);
}
\node[below] at (1.7,-0.05) {$p(12|34)$};
\node[below] at (5,-0.05) {$p(13|24)$};
\node[below] at (8.3,-0.05) {$p(14|23)$};
\end{tikzpicture}
\caption{The moduli space $\mathsf M_4=\overline M_{0,4}\simeq\mathbf P^1$ and its three boundary points, each represented by a nodal curve with two components. Since any two points of $\mathbf P^1$ are linearly equivalent, the preimages of $p(12|34)$ and $p(14|23)$ in $M_4(d)$ have isomorphic associated line bundles. Their Gysin images of $1$ therefore agree by Corollary~\ref{push form} and its proof. The sections and the fibers themselves can differ.}\label{fig:M04}
\end{figure}

For $n\geq3$ we denote by $\mathsf{M}_n$ the space of $n$-pointed stable curves of genus $0$, so the space usually denoted $\overline{M}_{0,n}$. There is a stabilization map $s:M_n(d)\to \mathsf{M}_n,$ which forgets the map to $X$ and then stabilizes the underlying prestable $n$-pointed curve. We have $\mathsf{M}_4\simeq\mathbf{P}^1$ and inside this space we have three points corresponding to stable curves with point splittings $(12|34)$, $(13|24)$ and $(14|23)$. We denote the resulting points $p(ij|kl)\in \mathsf{M}_4$. The point for us is that, since $\mathsf{M}_4\simeq \mathbf{P}^1$, the three line bundles $\OO_{\mathsf{M}_4}(p(ij|kl))$ are all equivalent. This is what we will use in proving WDVV. See Figure~\ref{fig:M04}.

\subsection{Chains} We are going to introduce several very similarly flavoured spaces of \emph{chains}. In some sense ``chains'' is a bad name. Really these are tuples of stable maps with coincidence conditions on their evaluations in $X$. They become chains upon gluing the outgoing point of each map to the ingoing point of the next. For each coincidence we have a line bundle, the tensor product of the tangent lines to the two branches, giving the smoothing line at the resulting node.

We let $\bd=(d_0,\ldots,d_r)$ denote a sequence of effective degrees. We write $w(\bd)=\sum d_i$ for the \emph{weight} of the sequence and $\ell(\bd)=r+1$ for its \emph{length}. We assume that $d_i\neq 0$ for all $0<i<r$. Now associated to $\bd$ with $r\geq1$ is a space
\[
M_4(\bd):=M_3(d_0)\times_X M_2(d_1)\times_X\cdots\times_X M_2(d_{r-1})\times _X M_3(d_r),
\]
where the $j$th fiber product matches the last marked point of the $(j-1)$th factor with the first of the $j$th. Here we index the factors by $0,\ldots,r$. We are thinking of $M_4(\bd)$ as a four-pointed object, with the first two markings on $M_3(d_0)$ and the last two on $M_3(d_r)$. For $r=0$ we set $M_4((d)):=M_4(d)$.

\begin{definition} Let $\bd=(d_0,\ldots,d_r)$ and fix $0<i\leq r$. Then we denote by $\bd\{i\}$ the sequence obtained by deleting the $i$th comma in $\bd$ and then summing the elements on either side of it. \end{definition}

\begin{remark} We have $\ell(\bd\{i\})=\ell(\bd)-1$ and $w(\bd)=w(\bd\{i\}).$ For an explicit example, if $\bd=(d_0,d_1,d_2,d_3)$ then $\bd\{2\}=(d_0,d_1+d_2,d_3).$ \end{remark}

There is then a natural gluing morphism
\[
g(\bd;\bd\{i\}):M_4(\bd)\to M_4(\bd\{i\}),
\]
attaching the outgoing point of the $(i-1)$th curve to the ingoing point of the $i$th curve. By a standard calculation its normal bundle is given by the line bundle
\[
N_i:=\pi_{i-1}^*L_+\dl\otimes\pi_i^* L_-\dl,
\]
where $\pi_j$ denotes projection onto the $j$th factor. We can compose gluing morphisms and eventually we obtain $g(\bd):M_4(\bd)\to M_4(w(\bd))$.

\subsection{The boundary of \texorpdfstring{$M_4(d)$}{M4(d)}}\label{subsec:boundary}
Let us now consider the derived fiber $s^{-1}(p(12|34))$ of the stabilization map $s:M_4(d)\to\mathsf M_4$. In forgetting the map to the target we would like to remember a little more than the underlying curve, namely how the degree $d$ is distributed amongst its components. For this purpose we factor $s$ through a stack introduced by Costello \cite{Costello}.

\emph{Labelled prestable curves.} Let $\pM_{0,n,d}$ denote the stack of $n$-pointed prestable curves of genus $0$ whose irreducible components are labelled by elements of $\eff$ summing to $d$, such that every component labelled $0$ is stable, that is, carries at least three special points. We refer to \cite[\S2]{Costello} for the precise definition, which requires the labelling to be compatible with degenerations. Costello allows labels in any commutative monoid in which $a+a'=0$ implies $a=a'=0$ and every element has only finitely many decompositions $a=a_1+a_2$; the monoid $\eff$ has both properties by Subsection~\ref{subsec:Novikov}.
By \cite[Proposition 2.0.2]{Costello} the forgetful morphism $\pM_{0,n,d}\to\pM_{0,n}$ is \'etale, so $\pM_{0,n,d}$ is a smooth Artin stack. Labelling each component of the domain of a stable map by its degree defines a morphism
\[
\phi:M_n(d)\to\pM_{0,n,d},
\]
with the required behavior in families, since the curve class is locally constant in a family of maps and adds under specialization to components. The lift of the underlying curve map from the classical truncation to $M_n(d)$ is unique up to contractible choice by \'etaleness, applied successively to the truncation tower. Equivalently, one may use the open part of the mapping stack over labelled curves where the degrees agree with the labels.

For $n\geq3$, $s=\st\circ\phi$, where $\st:\pM_{0,n,d}\to\pM_{0,n}\to\mathsf M_n$ forgets the labels and stabilizes. In families one may add auxiliary smooth markings \'etale locally until the curve is stable, then forget those markings successively and contract the unstable components. Uniqueness of stabilization gives independence of the auxiliary markings and descent. See \cite[proof of Theorem~3.6, Case~I, and Proposition~3.10]{BM}.

For $a\in\eff$ with $d-a\in\eff$, let $\Delta(a)\subseteq\pM_{0,4,d}$ be the locus of curves having a node that separates the markings $1,2$, together with components of total label $a$, from the markings $3,4$, together with components of total label $d-a$; we say that such a node has \emph{type} $a$. More generally, for $\bd=(d_0,\ldots,d_r)$ with $r\geq1$, $w(\bd)=d$ and $d_i\neq0$ for $0<i<r$, put
\[
\pM(\bd):=\pM_{0,3,d_0}\times\pM_{0,2,d_1}\times\cdots\times\pM_{0,2,d_{r-1}}\times\pM_{0,3,d_r},
\]
with markings as for $M_4(\bd)$, and let $\mathrm{gl}(\bd):\pM(\bd)\to\pM_{0,4,d}$ be the gluing morphism. Note that $\pM_{0,3,0}$ is a point. These fit into a commutative square
\begin{equation}\label{eq:gluingsquare}
\begin{tikzcd}
M_4(\bd) \arrow[r, "g(\bd)"] \arrow[d, "\phi_\bd"'] & M_4(d) \arrow[d, "\phi"]\\
\pM(\bd) \arrow[r, "\mathrm{gl}(\bd)"'] & \pM_{0,4,d},
\end{tikzcd}
\end{equation}
where $\phi_\bd$ is the product of the labelling maps of the factors.

\begin{lemma}\label{lem:prestable} The following hold on the smooth stack $\pM_{0,4,d}$.
\begin{enumerate}
\item Each $\Delta(a)$ is a smooth divisor, and the $\Delta(a)$ cross normally: near any point, the $\Delta(a)$ passing through it are distinct coordinate hyperplanes of a local coordinate system.
\item As effective Cartier divisors, $\st^*p(12|34)=\sum_a\Delta(a)$.
\item Let $a_1,\ldots,a_r$ be distinct. Then $\Delta(a_1)\cap\cdots\cap\Delta(a_r)$ is empty unless, after reordering, $a_{j+1}-a_j\in\eff\setminus\{0\}$ for $1\leq j<r$. In that case $\mathrm{gl}(\bd)$ is an isomorphism onto $\Delta(a_1)\cap\cdots\cap\Delta(a_r)$, where
\[
\bd=(a_1,\,a_2-a_1,\,\ldots,\,a_r-a_{r-1},\,d-a_r),
\]
and the normal bundle of $\Delta(a_j)$, restricted to $\pM(\bd)$, is the tensor product $T_+\otimes T_-$ of the tangent lines of the two branches at the $j$th node.
\end{enumerate}
\end{lemma}

\begin{proof} \emph{Local coordinates.} Let $C$ be a point of $\pM_{0,4,d}$ with nodes $q_1,\ldots,q_m$. Since $\pM_{0,4,d}$ is \'etale over the smooth stack $\pM_{0,4}$, we can work in a smooth chart at $C$, with the smoothing parameters of the miniversal deformation of the underlying prestable curve among its local coordinates. By the deformation theory of nodal curves \cite[\S1]{DM}, this base is smooth, with local coordinates $t_1,\ldots,t_m,\ldots$ such that the locus where $q_k$ remains a node is $\{t_k=0\}$, and the normal direction to this locus is $T_+\otimes T_-$ at $q_k$. Indeed, near $q_k$ the miniversal family is given by $xy=t_k$, with $x$ and $y$ coordinates on the two branches, and the conormal generator $t_k$ transforms as the product of the two branch cotangent coordinates. Thus near $C$, $\Delta(a)$ is the union of the hyperplanes $\{t_k=0\}$ over the nodes $q_k$ of type $a$.

\emph{Each type occurs at most once.} The nodes of $C$ separating $\{1,2\}$ from $\{3,4\}$ form a chain $q_{k_1},\ldots,q_{k_s}$ along a path in the dual tree of $C$, ordered from the side of $1,2$. For $1\leq j<s$ let $B_j$ be the connected subcurve, including all unmarked side branches, lying between $q_{k_j}$ and $q_{k_{j+1}}$. It carries no marking and meets the rest of $C$ in exactly two points. A tree of $v$ components meeting the rest of the curve in two points carries exactly $2(v-1)+2=2v<3v$ special points, so not all components of $B_j$ can be stable. Hence some component of $B_j$ has a nonzero label, and if $q_{k_j}$ has type $a_j$, then $a_{j+1}-a_j$ is the total label of $B_j$, which lies in $\eff\setminus\{0\}$. In particular distinct separating nodes for this partition have distinct types. So near $C$ each $\Delta(a)$ is a single coordinate hyperplane, if it passes through $C$ at all, which proves (1). The types along the chain increase, which proves the first assertion of (3).

\emph{Cutting in families.} Work on a smooth chart where the nodes in question are labelled locally. The chosen intersection is cut out by the smoothing parameters of the specified nodes. Over this whole locus, each of these nodes gives a section of the singular locus of the family, locally the section $x=y=0$ in $xy=0$. Its type singles it out uniquely, and the two sets of markings distinguish the two branches. Hence each section and its branch order descend, and every isomorphism of the marked labelled family preserves them.

Cut along precisely these sections. Locally over a ring $A$ this amounts to replacing the two branches of $\operatorname{Spec} A[x,y]/(xy)$ by the disjoint union of $\operatorname{Spec} A[x]$ and $\operatorname{Spec} A[y]$ with their origins marked. This operation is compatible with arbitrary base change within the intersection, including nonreduced bases. It glues to the partial normalization with the two new markings at each cut. The successive pieces have total labels $a_1,a_2-a_1,\ldots,d-a_r$. Replacing a node by the new markings preserves the special points on each component. Thus cutting gives an inverse to $\mathrm{gl}(\bd)$ on families and isomorphisms. In particular the gluing map is a closed immersion onto the indicated intersection. The coordinate calculation gives its individual normal lines.

\emph{The pullback of $p(12|34)$.} The curve $\st(C)$ equals $p(12|34)$ if and only if $C$ has a node separating $\{1,2\}$ from $\{3,4\}$. So the support of $\st^*p(12|34)$ is $\bigcup_a\Delta(a)$. The other nodes can be smoothed independently while keeping the specified one. Thus at a generic point of $\Delta(a)$, $C$ has exactly one node and two components, each with three special points, so the underlying four-pointed curve is stable. The locus of stable curves is open \cite[Proposition~4.7]{BM}. On this unlabelled open locus stabilization is the identity. On its labelled preimage $\st$ is the \'etale forgetful map, and $\st^*p(12|34)$ has multiplicity one along $\Delta(a)$. Since $\pM_{0,4,d}$ is smooth, an effective Cartier divisor on it is determined by its multiplicities along the components of its support, and (2) follows.\end{proof}

\begin{remark} Equivalently, if $t$ is a local coordinate on $\mathsf M_4$ at $p(12|34)$, then near a point whose nodes separating $\{1,2\}$ from $\{3,4\}$ are $q_{k_1},\ldots,q_{k_s}$, one has $\st^*t=(\text{unit})\cdot t_{k_1}\cdots t_{k_s}$: contracting a chain of rational bridges multiplies the smoothing parameters of its nodes, as is familiar from logarithmic geometry \cite{Kato}. In the unlabelled stack $\pM_{0,4}$ the same divisor is still normal crossings, but it crosses itself, since different nodes along the chain can belong to the same boundary divisor. This is why the inclusion--exclusion of Lee \cite[Proposition 11]{LeeQK}, which takes place in the unlabelled stack, is organized by chains of rational edges. The labels separate the branches, and the self-crossings become crossings of the distinct smooth divisors $\Delta(a)$.\end{remark}

\begin{lemma}\label{lem:gluing} For every $\bd=(d_0,\ldots,d_r)$ with $r\geq1$, $w(\bd)=d$ and $d_i\neq0$ for $0<i<r$, the square \eqref{eq:gluingsquare} is derived cartesian. In particular $g(\bd)$ is a closed immersion, and for $r=1$ its image $D(\bd)=\phi^{-1}\Delta(d_0)$ is a virtual Cartier divisor on $M_4(d)$ with normal bundle $N_1$.\end{lemma}

\begin{proof} Let $\mathcal P:=M_4(d)\times_{\pM_{0,4,d}}\pM(\bd)$ be the derived fiber product and let $\psi:M_4(\bd)\to\mathcal P$ be the gluing morphism. To construct it in families we use the mapping property of gluing along marked sections. Locally the ring of the glued family at a split node is modelled by $A[x]\times_A A[y]$, the homotopy pullback along the two evaluations at zero. Mapping such a scheme gluing into the smooth projective target identifies maps with maps on the pieces together with the specified matches at the sections. For this global mapping property see \cite[\S3.1, discussion preceding Corollary~3.1.8]{MR}. It is important here to apply the mapping functor into $X$, since a pushout of schemes along closed immersions need not be a pushout of stacks. Iterating gives the required map over $\pM(\bd)$.

On classical truncations $\psi$ is an isomorphism. Indeed, a stable map whose labelled domain lies in the image of $\mathrm{gl}(\bd)$ is the same thing as an $(r+1)$-tuple of stable maps whose evaluations at consecutive outgoing and ingoing points agree, glued at these points; this is the classical compatibility of stable maps with gluing \cite{BM,Behrend}, \cite[\S7]{Costello}.

To compare the derived structures, note that $\mathcal P$ and $M_4(\bd)$ both lie over $\pM(\bd)$. Consider a point of $\mathcal P$, given by $f:C\to X$ with $C=C_0\cup\cdots\cup C_r$ glued at nodes $q_1,\ldots,q_r$, and write $f_i=f|_{C_i}$. By base change and Subsection \ref{subsec:stablemaps}, the relative tangent complex of $\mathcal P$ over $\pM(\bd)$ is $R\Gamma(C,f^*T_X)$. On the other hand, $M_4(\bd)$ is cut out of the product $M_3(d_0)\times M_2(d_1)\times\cdots\times M_3(d_r)$ by the conditions that consecutive evaluations agree, so its relative tangent complex over $\pM(\bd)$ is the fiber of
\[
\bigoplus_{i=0}^rR\Gamma(C_i,f_i^*T_X)\longrightarrow\bigoplus_{k=1}^rT_{X,f(q_k)},
\]
where the arrow is the difference of the two evaluations at each node. Restriction to the pieces gives the comparison from $R\Gamma(C,f^*T_X)$ to this fiber. Its composite with the differential of gluing is the identity on the fiber, since restriction recovers both the infinitesimal maps and their prescribed matches. It therefore suffices to show that restriction is an equivalence. The partial normalization sequence
\[
 0\longrightarrow\OO_C\longrightarrow\bigoplus_{i=0}^r\OO_{C_i}
 \longrightarrow\bigoplus_{k=1}^r\OO_{q_k}\longrightarrow0,
\]
with the terms viewed on $C$, identifies this restriction with an equivalence after tensoring with $f^*T_X$ and taking derived sections. Both relative cotangent complexes over $\pM(\bd)$ are perfect, so derived Nakayama gives $\mathbb L_\psi=0$. The map is locally of finite presentation between derived Deligne--Mumford stacks and representable since its truncation is an isomorphism. Hence $\psi$ is \'etale. An \'etale map inducing an isomorphism on truncations is an equivalence, as one checks on affine charts by \cite[Theorem~7.5.0.6]{HA}.

The remaining assertions follow by base change from Lemma \ref{lem:prestable}. The morphism $\mathrm{gl}(\bd)$ is a closed immersion, hence so is $g(\bd)$. For $r=1$ the image of $\mathrm{gl}(\bd)$ is the smooth divisor $\Delta(d_0)$, with normal bundle $T_+\otimes T_-$ by Lemma~\ref{lem:prestable}(3). Its pullback along $\phi$ is a virtual Cartier divisor with normal bundle $\phi^*(T_+\otimes T_-)=L_+\dl\otimes L_-\dl=N_1$, since the cotangent lines $L_\pm$ are pulled back from the prestable stack.
\end{proof}

In the same way, the gluing morphisms $g(\bd;\bd\{i\})$ are closed immersions with normal bundles $N_i$, as stated above. By Lemma \ref{lem:prestable}(2) and Lemma \ref{lem:gluing}, we have an equality of virtual Cartier divisors on $M_4(d)$
\begin{equation}\label{eq:divisor}
s^*p(12|34)=\phi^*\st^*p(12|34)=\sum_{\bd:\,w(\bd)=d,\,\ell(\bd)=2}D(\bd).
\end{equation}

\begin{lemma}\label{baby WDVV}Let $D(12|34):=s^{-1}(p(12|34))$ be the derived fiber of the stabilization map $M_4(d)\to \mathsf{M}_4$ over the point $p(12|34)$. Then we have
\begin{equation}\label{eq:babyWDVV}
(\iota_{D(12|34)})_!1=\sum_{\substack{\bd=(d_0,\ldots,d_r)\\ w(\bd)=d,\ r\geq 1}}g(\bd)_!K_r(N_1,\ldots,N_r).
\end{equation}
\end{lemma}

\begin{proof} We apply Corollary \ref{push form} to the sum \eqref{eq:divisor}, whose summands are indexed by the $a\in\eff$ with $d-a\in\eff$, $D(\bd)=\phi^*\Delta(a)$ for $\bd=(a,d-a)$. On the smooth stack $\pM_{0,4,d}$ the divisors $\Delta(a)$ cross normally, so their derived and classical intersections agree. Derived intersections commute with pullback, so for $J=\{a_1,\ldots,a_r\}$ the derived intersection of the $\phi^*\Delta(a_j)$ is $\phi^{-1}\big(\Delta(a_1)\cap\cdots\cap\Delta(a_r)\big)$. By Lemma \ref{lem:prestable}(3) this is empty unless the $a_j$ form a chain, and in that case Lemma \ref{lem:gluing} identifies it with $g(\bd):M_4(\bd)\to M_4(d)$, for $\bd$ as in Lemma \ref{lem:prestable}(3). The normal bundle of $D_J$ in $D_{J\setminus\{a_j\}}$ is the pullback of the normal bundle of $\Delta(a_j)$, which is $N_j$. Finally, $J\mapsto\bd$ is a bijection between the nonempty sets $J$ forming chains and the sequences $\bd$ with $w(\bd)=d$, $r=|J|\geq1$ and $d_i\neq0$ for $0<i<r$. So Corollary \ref{push form} gives \eqref{eq:babyWDVV}.\end{proof}

The simplest instance of the identification of intersections used in the proof is
\[
M_4((d_0,d_1,d_2))\simeq M_4((d_0+d_1,d_2))\times_{M_4(d_0+d_1+d_2)}M_4((d_0,d_1+d_2)),\qquad d_1\neq0.
\]

\section{The quantum product}\label{sec:product}

\subsection{Novikov variables}\label{subsec:Novikov} Let $\eff=\eff(X)\subset H_2(X;\zed)$ denote the monoid of effective curve classes, that is, classes of effective $1$-cycles, including $0$. Fix an integral ample class $\omega$ on $X$. Then $\omega\cdot d$ is a positive integer for every $d\in\eff\setminus\{0\}$, and for each $c$ the set $\{d\in\eff:\omega\cdot d\leq c\}$ is finite. Indeed, embed $X$ by a very ample multiple of $\omega$. In bounded degree the cycles lie in finitely many projective Chow varieties, each with finitely many connected components, and the integral homology class is constant in a connected family. In particular each $d\in\eff$ has only finitely many decompositions $d=d_0+\cdots+d_r$ with $d_i\in\eff$ and $d_i\neq0$ for $i\geq1$.

For a graded $S^*(\pt)$-module $A$ we write
\[
A[[\eff]]:=\prod_{d\in\eff}A\,Q^d,
\]
and set $\Nov:=S^*(\pt)[[\eff]]$, the \emph{Novikov ring}, with multiplication $Q^{d}Q^{d'}=Q^{d+d'}$; this is well defined by the finiteness just noted. If $A$ is an $S^*(\pt)$-algebra then $A[[\eff]]$ is a $\Nov$-algebra. We filter $A[[\eff]]$ by
\[
F^kA[[\eff]]:=\prod_{\omega\cdot d\geq k}A\,Q^d,
\]
which we call the \emph{Novikov filtration}. It is complete and separated ($\bigcap_kF^k=0$), it is multiplicative ($F^k\cdot F^l\subseteq F^{k+l}$), and $F^1$ consists of the series without constant term. We write $a\equiv b\pmod{F^1}$, or simply ``modulo positive Novikov degree'', when $a-b\in F^1$. The topology is independent of $\omega$ since the finite sets of bounded degree for either ample class exhaust $\eff$. We use the completed grading, allowing series whose homogeneous degrees vary with $d$.

\subsection{Products} We now define a product on the \emph{descendant space} $DS^*(X)[[\eff]]$, where $DS^*(X):=S^*(X\times B\GM)$.

\begin{figure}[ht]
\centering
\begin{tikzpicture}[scale=1.0]
\draw (0,0) circle (0.6); \node at (0,0) {$d_0$};
\draw (1.2,0) circle (0.6); \node at (1.2,0) {$d_1$};
\node at (2.35,0) {$\cdots$};
\draw (3.5,0) circle (0.6); \node at (3.5,0) {$d_r$};
\fill (-0.52,0.3) circle (1.5pt) node[left] {$1$};
\fill (-0.52,-0.3) circle (1.5pt) node[left] {$2$};
\fill (0.6,0) circle (1.5pt); \node[above] at (0.6,0.62) {$N_1$}; \draw[gray] (0.6,0.1) -- (0.6,0.6);
\fill (1.8,0) circle (1.5pt); \node[above] at (1.8,0.62) {$N_2$}; \draw[gray] (1.8,0.08) -- (1.8,0.55);
\fill (2.9,0) circle (1.5pt); \node[above] at (2.9,0.62) {$N_r$}; \draw[gray] (2.9,0.08) -- (2.9,0.55);
\fill (4.1,0) circle (1.5pt); \node at (4.3,-0.28) {$+$};
\draw[dashed,->] (4.15,0) -- (5.9,0) node[right] {$X\times B\GM$};
\node[above] at (5.35,0.12) {$N_{r+1}$ \scriptsize (pending)};
\end{tikzpicture}
\caption{A point of $R_\bd$, $\bd=(d_0,\ldots,d_r)$, drawn after gluing. The degrees are $d_0,\ldots,d_r$, the inputs are at $1,2$ on the first factor and the output at $+$ on the last. In defining $\star$ we evaluate $K_{r+1}$ on the normal lines $N_1,\ldots,N_r$ and the pending normal $N_{r+1}$, the tensor product of the dual outgoing cotangent line and the dual universal line on $B\GM$.}\label{fig:chain}
\end{figure}
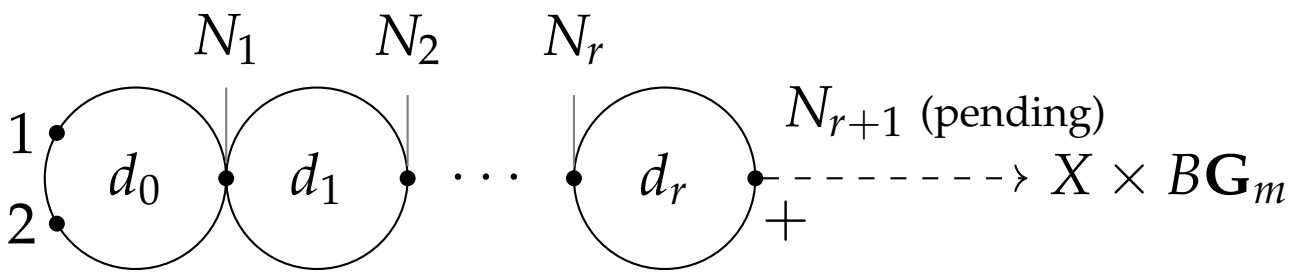

Again we will make notational use of effective degree sequences $\bd=(d_0,\ldots,d_r)$, now with $d_i\neq0$ for all $1\leq i\leq r$. We set
\[
R_\bd:=M_3(d_0)\times_X M_2(d_1)\times_X\cdots\times_X M_2(d_r)\times B\GM,
\]
with factors indexed by $0,\ldots,r$ as before (so $R_{(d_0)}=M_3(d_0)\times B\GM$). Now on $R_\bd$ there are $r+1$ natural line bundles $N^R_i$. The first $r$ are given by $N^R_i=\pi_{i-1}^*L_+\dl\otimes \pi_{i}^*L_-\dl$ for $1\leq i\leq r$ as before. At the rightmost end we have a slightly different prescription, namely $N^R_{r+1}=\pi_{r}^*L_+\dl\otimes U\dl$, where $U$ is the universal line on $B\GM$. On $M_3(d_0)$ we take for $L_+$ the cotangent line at the third marking. We call $N^R_{r+1}$ the \emph{pending normal} (Figure~\ref{fig:chain}).

Recall that $J_i:M_n(d)\to X\times B\GM$ is simply $\ev_i\times L_i$. We denote abusively by $J_i$, $i=1,2$, the compositions
\[
R_\bd\rightarrow M_3(d_0)\xrightarrow{\ev_i\times L_i} X\times B\GM.
\]
Finally let $h(\bd)$ denote evaluation at the outgoing point times the identity on $B\GM$. For $r=0$ we mean $\ev_3\times\idt$ on $M_3(d_0)\times B\GM$. Otherwise we use $\ev_2$ on $M_2(d_r)$. These maps belong to $P$. Indeed, leaving aside $B\GM$, we have a proper quasi-smooth Deligne--Mumford stack since each coincidence is imposed by pulling back the diagonal of the smooth target. Evaluation to $X$ is proper by separatedness of $X$ and quasi-smooth by the cotangent triangle since $X$ is smooth. Taking the product with $\idt_{B\GM}$ is just base change.

\begin{definition}\label{def:star} For $a,b \in DS^*(X)=S^*(X\times B\GM)$ we define
\begin{equation}\label{eq:star}
a\star b=\sum_{\bd} Q^{w(\bd)}h(\bd)_!\Big(J_1^*a\, J_2^*b\,K_{\ell(\bd)}(N^R_1,\ldots,N^R_{\ell(\bd)})\Big)\in DS^*(X)[[\eff]],
\end{equation}
and we extend $\star$ to $DS^*(X)[[\eff]]$ by continuous graded $\Nov$-bilinearity.\end{definition}

\begin{remark}
The coefficient of $Q^d$ in \eqref{eq:star} is a finite sum by Subsection~\ref{subsec:Novikov}. The same holds after expanding any two input series. Equivalently one multiplies finite truncations and passes to the limit, since $F^k\star F^\ell\subseteq F^{k+\ell}$. Exchanging the first two markings on $M_3(d_0)$ exchanges $J_1,J_2$ and preserves the normal lines and output map. Thus
\[
 a\star b=(-1)^{|a||b|} b\star a
\]
for homogeneous inputs. We extend all identities by linearity and continuity.
\end{remark}

\begin{remark}[Grading] The product $\star$ is homogeneous for the usual grading of quantum cohomology. For $\bd=(d_0,\ldots,d_r)$, the map $R'_\bd:=M_3(d_0)\times_XM_2(d_1)\times_X\cdots\times_XM_2(d_r)\to X$ given by the outgoing evaluation has relative virtual dimension $\sum_i\int_{d_i}c_1(T_X)-r$, and $K_{r+1}$ has degree $-2r$. So each summand of $a\star b$ in \eqref{eq:star} has degree $\deg a+\deg b-2\int_{w(\bd)}c_1(T_X)$, and $\star$ preserves degrees if we set $\deg Q^d:=2\int_dc_1(T_X)$.\end{remark}

\subsection{Low-order terms}\label{subsec:loworder}
Let us compute the product modulo $F^2$, i.e.\ discarding terms of $\omega$-degree at least $2$. A nonzero effective class has $\omega$-degree at least $1$. Thus the only sequences $\bd$ with $\omega\cdot w(\bd)\leq1$ and $d_i\neq0$ for $i\geq1$ are $\bd=(0)$, and $\bd=(d)$ or $\bd=(0,d)$ with $\omega\cdot d=1$.

\begin{proposition}\label{prop:loworder} For $a,b\in DS^*(X)$ we have, modulo $F^2$,
\begin{multline*}
a\star b\equiv\pi^*(z^*a\,z^*b)+\sum_{\omega\cdot d=1}Q^d\Big(\pi^*(\ev_3)_!\big(J_1^*a\,J_2^*b\big)\\
+(\ev_2\times\idt)_!\Big(\ev_1^*(z^*a\,z^*b)\,K_2\big(L_1\dl,\;L_2\dl\otimes U\dl\big)\Big)\Big),
\end{multline*}
where $\pi:X\times B\GM\to X$ and $z:X\to X\times B\GM$ are as in Section \ref{sec:QS}, the second term is a pushforward from $M_3(d)$, and the third is a pushforward from $M_2(d)\times B\GM$.\end{proposition}

\begin{proof} For $\bd=(0)$ we have $R_{(0)}=M_3(0)\times B\GM=X\times B\GM$, the cotangent lines on $M_3(0)$ are trivial, so $J_i=z\circ\pi$, $h=\idt$ and $K_1=1$; this gives the first term. For $\bd=(d)$ we have $R_{(d)}=M_3(d)\times B\GM$, $K_1=1$ and $h=\ev_3\times\idt$, giving the second term by base change along $\pi$. For $\bd=(0,d)$ the fiber product $M_3(0)\times_XM_2(d)$ is $M_2(d)$, the maps $J_1,J_2$ both become $z\circ\ev_1$, the normal line at the node is $N_1=L_1\dl$ because the cotangent line of $M_3(0)$ is trivial, the pending normal is $N_2=L_2\dl\otimes U\dl$, and $h=\ev_2\times\idt$. This gives the third term.\end{proof}

The second term is the classical three-point contribution. The third term is a correction coming from chains with a single two-pointed component, and it is absent in ordinary cohomology, where $K_2=0$. In $K$-theory $K_2=-\beta$, so the third term is $-\beta\,\pi^*(\ev_2)_!\ev_1^*(z^*a\,z^*b)$, which is the first-order term in the expansion of Givental's inverse quantum pairing; compare Appendix \ref{app:coordinates}. Under (H1) of Appendix~\ref{app:coordinates}, $K_2(L_1\dl,L_2\dl\otimes U\dl)=\Theta_2\big(\iota(\psi_1),\iota F(\psi_2,z)\big)$ with $\psi_i=e(L_i)$ and $z=e(U)$. The example at the end of Appendix~\ref{app:coordinates} shows how a positive power of $z$ survives the pushforward even for two primary inputs.

\begin{remark}[The two ends of a chain]\label{rem:physics}
In the diagram for a product one end of the chain is joined to the third marking of $M_3(d_0)$ and the other is free. In a four-point integral that free end is joined to a second three-point vertex. The same weight now depends on the lines at the two ends in exactly the same way. In coordinates the tensor that contracts the two vertices is the \emph{descendant propagator} of Appendix~\ref{app:coordinates}. The term refers to this contraction rule. A choice of which vertex supplies the output determines how the tensor is used. Proposition~\ref{prop:reversal} proves its symmetry.
\end{remark}

\subsection{WDVV} We now want to prove the associativity of the product above.

\begin{definition}
Let $\bd'=(d_0',\ldots,d_{r'}')$ be a degree sequence with $d_i'\neq0$ for $1\leq i\leq r'$, and set
\[
T(\bd'):=M_4(d_0')\times_X M_2(d_1')\times_X\cdots\times_X M_2(d_{r'-1}')\times_X M_2(d_{r'}')\times B\GM.
\]
\end{definition}

As before we have $r'+1$ line bundles $N_i^T$, the last being the pending normal. By the same abuse of notation we write $J_i$ $(i=1,2,3)$ for the compositions
\[
T(\bd')\to M_4(d'_0)\xrightarrow{\ev_i\times L_i} X\times B\GM.
\]
Finally, we denote by $q(\bd')$ the composition
\[
T(\bd')\to M_2(d'_{r'})\times B\GM\xrightarrow{\ev_+\times \idt} X\times B\GM
\]
(with $M_2(d'_{r'})$ replaced by $M_4(d'_0)$ and $\ev_+$ by $\ev_4$ if $r'=0$). The same diagonal and cotangent-triangle argument used for $h$ shows that $q(\bd')\in P$. Its relative virtual dimension is $1+\int_{w(\bd')}c_1(T_X)-r'$, since the first factor now has one extra marking.

\begin{remark} In the WDVV calculation we split the first factor $M_4(d'_0)$. The chain attached at its fourth marking stays with the output.\end{remark}

\begin{theorem}\label{thm:assoc}\pdfbookmark[3]{\thetheorem. Associativity}{qg.thm:assoc} The product $\star$ on $DS^*(X)[[\eff]]$ is associative and graded-commutative. \end{theorem}

\begin{proof}
By continuity and graded $\Nov$-multilinearity it suffices to treat homogeneous $a,b,c\in DS^*(X)$. Let $1_{p(ij|kl)}=e(\OO_{\mathsf M_4}(p(ij|kl)))$ and set
\begin{equation}\label{eq:W}
W_{(ij|kl)}(a,b,c)=\sum_{\bd'}Q^{w(\bd')}q(\bd')_!\Big(J_1^*a\,J_2^*b\,J_3^*c\,
K_{r'+1}(N_1^T,\ldots,N_{r'+1}^T)\,
s^*1_{p(ij|kl)}\Big).
\end{equation}
Here $s:T(\bd')\to\mathsf M_4$ is the stabilization map composed with the projection, denoted $\pi$, onto the first factor. Our main goal is to prove
\begin{equation}\label{eq:WDVV}
W_{(12|34)}(a,b,c)=(a\star b)\star c.
\end{equation}
Fix $\bd'=(\delta,d'_1,\ldots,d'_{r'})$. We will dispense with the common factor $Q^{w(\bd')}$ until we come to sum. By Lemma~\ref{baby WDVV} the contribution to \eqref{eq:W} indexed by $\bd'$ is a sum over $\bd=(d_0,\ldots,d_r)$ with $w(\bd)=\delta$ and $r\geq1$ of terms
\[
q(\bd')_!
\Big(J_1^*a\,J_2^*b\,J_3^*c\,
K_{r'+1}(N_1^T,\ldots,N_{r'+1}^T)\,
\pi^*g(\bd)_!K_r(N_1,\ldots,N_r)\Big).
\]

Replacing the leftmost factor $M_4(\delta)$ with $M_4(\bd)$ defines
\[
\mathcal F:=M_4(\bd)\times_X M_2(d'_1)\times_X\cdots
\times_X M_2(d'_{r'})\times B\GM.
\]
In other words $\mathcal F$ fits into the fiber square
\[
\begin{tikzcd}
\mathcal F \arrow[r, "\rho"] \arrow[d, "\widetilde g"'] & M_4(\bd) \arrow[d, "g(\bd)"]\\
T(\bd') \arrow[r, "\pi"'] & M_4(\delta).
\end{tikzcd}
\]
An application of base change implies that
\[
\pi^*g(\bd)_!K_r(N_1,\ldots,N_r)
=\widetilde g_!\rho^*K_r(N_1,\ldots,N_r).
\]
The projection formula therefore rewrites the term as
\[
(q(\bd')\circ\widetilde g)_!\Big(\widetilde g^*\big(J_1^*a\,J_2^*b\,J_3^*c\,K_{r'+1}(N_1^T,\ldots,N_{r'+1}^T)
\big)\,\rho^*K_r(N_1,\ldots,N_r)\Big).
\]

Where is the iterated product in this expression? Let us indicate schematically where to put the parentheses.
\begin{multline*}
\Big(M_3(d_0),M_2(d_1),\ldots,M_2(d_{r-1}),M_3(d_r),M_2(d'_1),\ldots,M_2(d'_{r'}),B\GM\Big)\\
\sim\Big(M_3(d_0),M_2(d_1),\ldots,M_2(d_{r-1}),\big(M_3(d_r),M_2(d'_1),\ldots,M_2(d'_{r'}),B\GM\big)\Big).
\end{multline*}
Less schematically, we claim that we have a fiber square
\[
\begin{tikzcd}
\mathcal F \arrow[r, "v"] \arrow[d, "p"'] & R_{(d_0,\ldots,d_{r-1})} \arrow[d, "{h(d_0,\ldots,d_{r-1})}"]\\
R_{(d_r,d'_1,\ldots,d'_{r'})} \arrow[r, "J_1"'] & X\times B\GM.
\end{tikzcd}
\]

Indeed $h(d_0,\ldots,d_{r-1})$ is outgoing evaluation times the identity on $B\GM$. In pulling back by $J_1=(\ev_1,L_1)$ we match the evaluations in $X$ and take for the $B\GM$ coordinate of the inner chain the cotangent line $L_1$ at the first marking of the outer one. Thus $v^*U=p^*L_1$, where $U$ comes from the $B\GM$ factor of $R_{(d_0,\ldots,d_{r-1})}$. Now the first $r-1$ lines $N_i^R$ on $R_{(d_0,\ldots,d_{r-1})}$ pull back to $N_1,\ldots,N_{r-1}$ as usual. What becomes of the pending normal? It pulls back to
\[
v^*(L_+^\vee\otimes U^\vee)=L_+^\vee\otimes p^*L_1^\vee=N_r,
\]
where $L_+$ is the outgoing cotangent line of the inner chain. Naturality of the classes $K_r$ gives
\[
v^*K_r(N_1^R,\ldots,N_r^R)
=\rho^*K_r(N_1,\ldots,N_r).
\]
As for the lines on $R_{(d_r,d'_1,\ldots,d'_{r'})}$, these pull back to the corresponding normal lines on the outgoing part of $\mathcal F$, the pending normal included. Hence
\[
p^*K_{r'+1}(N_1^R,\ldots,N_{r'+1}^R)
=\widetilde g^*K_{r'+1}(N_1^T,\ldots,N_{r'+1}^T).
\]
Now we observe the equalities
\[
v^*J_1^*a=J_1^*a,\qquad
v^*J_2^*b=J_2^*b,\qquad
p^*J_2^*c=J_3^*c,
\]
where the maps on the right are those on $\mathcal F$.\footnote{Here we pay for our earlier abuse of notation.} Finally we have
\[
q(\bd')\circ\widetilde g
=h(d_r,d'_1,\ldots,d'_{r'})\circ p,
\]
whence the summand we are considering may be written as
\[
(h(d_r,d'_1,\ldots,d'_{r'})\circ p)_!\Big(v^*\big(J_1^*a\,J_2^*b\,K_r(N_1^R,\ldots,N_r^R)\big)\,
p^*\big(J_2^*c\,K_{r'+1}(N_1^R,\ldots,N_{r'+1}^R)\big)\Big),
\]
and an application of the projection formula rewrites this as
\[
h(d_r,d'_1,\ldots,d'_{r'})_!\Big(p_!v^*\big(J_1^*a\,J_2^*b\,K_r(N_1^R,\ldots,N_r^R)\big)\,J_2^*c\,K_{r'+1}(N_1^R,\ldots,N_{r'+1}^R)\Big).
\]
Base change gives $p_!v^*=J_1^*h(d_0,\ldots,d_{r-1})_!,$ so this becomes
\[
h(d_r,d'_1,\ldots,d'_{r'})_!\Big(J_1^*h(d_0,\ldots,d_{r-1})_!
\big(J_1^*a\,J_2^*b\,K_r(N_1^R,\ldots,N_r^R)\big)\,J_2^*c\,K_{r'+1}(N_1^R,\ldots,N_{r'+1}^R)\Big),
\]
which we recognize as the summand of $(a\star b)\star c$ with inner sequence $(d_0,\ldots,d_{r-1})$ and outer sequence $(d_r,d'_1,\ldots,d'_{r'})$. Each pair occurs exactly once. Indeed given $\mathbf a=(a_0,\ldots,a_m)$ and $\mathbf b=(b_0,\ldots,b_n)$ we have only to set
\[
 \bd=(a_0,\ldots,a_m,b_0),\qquad
 \bd'=(w(\mathbf a)+b_0,b_1,\ldots,b_n).
\]
This prescription works just as well if either tail is empty or $b_0=0$. The Novikov weights agree since $w(\bd')=w(\mathbf a)+w(\mathbf b)$, so summing gives \eqref{eq:WDVV}.

For the partition $23|14$, place the inputs in the order $b,c,a$. Moving the first factor past the next two contributes the Koszul sign. Since the weights and all Gysin shifts are even, we get
\[
\begin{aligned}
 W_{(23|14)}(a,b,c)&=(-1)^{|a|(|b|+|c|)} (b\star c)\star a\\
 &=a\star(b\star c)
\end{aligned}
\]
by graded commutativity. The point classes on $\mathsf M_4$ agree because their line bundles are isomorphic. Thus $W_{(12|34)}(a,b,c)=W_{(23|14)}(a,b,c)$, proving associativity.
\end{proof}

\section{Quantum \texorpdfstring{$S$}{S}-cohomology}\label{sec:QS}

\subsection{An idempotent lifting trick}
Let $\pi:X\times B\GM\to X$ be the projection and $z:X\to X\times B\GM$ the section classifying the trivial line, so that $z^*\pi^*=\idt$. We call the elements of the image of $\pi^*$ \emph{primary classes}. Since $z^*$ splits the inclusion we can speak of the \emph{primary summand}, which, as the example of $\mathbf P^1$ in Subsection~\ref{subsec:examples} shows, is \emph{not necessarily} closed under $\star$.

Now modulo positive Novikov degree the only contribution comes from $\bd=(0)$, i.e.\ from $R_{(0)}=M_3(0)\times B\GM=X\times B\GM$. The cotangent lines are trivial and $K_1=1$, so
\[
a\star b\equiv\pi^*(z^*a\,z^*b)\pmod{F^1}.
\]
In particular the primary class $\pi^*1=1$ is an idempotent modulo $F^1$ and multiplication by it reduces modulo $F^1$ to the projection $\pi^*z^*$ onto the primary summand. We lift this \emph{approximate idempotent} recursively by setting
\begin{equation}\label{eq:recursion}
u_0=1,\qquad u_{n+1}=3u_n\star u_n-2u_n\star u_n\star u_n.
\end{equation}
It will help to set $\epsilon_n=u_n\star u_n-u_n$ (so that we are aiming at $\epsilon_\infty=0$). Each $u_n$ has total degree zero. Associativity gives
\begin{align}
u_{n+1}-u_n&=\epsilon_n-2u_n\star\epsilon_n,\label{eq:udiff}\\
\epsilon_{n+1}&=4\epsilon_n\star\epsilon_n\star\epsilon_n
-3\epsilon_n\star\epsilon_n.\label{eq:eps}
\end{align}
From \eqref{eq:eps} we see that the Novikov filtration order of the error at least doubles at each step, and since $\epsilon_0\in F^1$ the sequence $\epsilon_n$ tends to zero in the Novikov topology. From \eqref{eq:udiff} we deduce that the sequence $u_n$ converges to a class $u$ satisfying
\[
u\star u=u,\qquad u\equiv1\pmod{F^1}.
\]

\begin{remark} The usual trick for lifting idempotents modulo nilpotent ideals is to use the polynomial $3t^2-2t^3$. Indeed this is $t-(t^2-t)(2t-1)$, i.e.\ one step of Newton's method for $t^2-t=0$, taking for the approximate inverse of the derivative $2t-1$ the derivative itself, namely $2t-1$ (note $(2t-1)^2=1+4(t^2-t)$). Hence the doubling of the filtration order in \eqref{eq:eps}. We wrote \eqref{eq:recursion} without a constant term since the full descendant algebra need not have a unit.\end{remark}

\begin{proposition}\label{prop:unique} The class $u$ is the unique $\star$-idempotent in $DS^*(X)[[\eff]]$ congruent to $1$ modulo $F^1$. In particular no choices have been made in its construction.\end{proposition}

\begin{proof} Let $v$ be another such idempotent and put $w=u-v\in F^1$. The limit $u$ has total degree zero and commutes with every element by graded commutativity and continuity. Thus $u$ and $v$ commute even if $v$ was not assumed homogeneous. Using their idempotence,
\[
w^{\star3}=u^{\star3}-3u^{\star2}\star v+3u\star v^{\star2}-v^{\star3}=u-3u\star v+3u\star v-v=w.
\]
Iterating, $w=w^{\star3^n}\in F^{3^n}$ for all $n$, so $w=0$ because the Novikov filtration is separated.\end{proof}

Now recall that if $A$ is an associative, possibly nonunital algebra with a central idempotent $e$, then $eA$ is a summand split off by multiplication by $e$. It has unit $e$ since $e\cdot e=e$, and multiplication $(ea)(eb)=e(ab).$ We apply this to $u$.

\begin{definition} Quantum $S$-cohomology is defined by
\[
QS^*(X):=u\star DS^*(X)[[\eff]]\subseteq DS^*(X)[[\eff]].
\]
\end{definition}

We can in fact regard this as a product on $S^*(X)[[\eff]]$. We stress that the identification below need not realize it as the primary summand of $DS^*(X)[[\eff]]$.

\begin{proposition}\label{prop:deformation}
The restriction map $z^*:QS^*(X)\to S^*(X)[[\eff]]$ is an isomorphism of complete $\Nov$-modules. Under this identification, the product on $QS^*(X)$ reduces modulo $F^1$ to the original product on $S^*(X)$.
\end{proposition}

\begin{proof}
Put $E=u\star(-)$ and consider the endomorphism $A=z^*E\pi^*$ of the module of primary classes. By the degree-zero calculation $E-\pi^*z^*$ and $A-\idt$ take $F^k$ into $F^{k+1}$ for all $k$. Thus $A$ is invertible by a convergent geometric series. Given $a\in S^*(X)[[\eff]]$, the class $E\pi^*A^{-1}a$ belongs to $QS^*(X)$ and restricts to $a$, proving surjectivity. For injectivity suppose $b\in QS^*(X)$ and $z^*b=0$. Since $u\star b=b$ we have
\[b=u\star b-\pi^*z^*b.\]
The operator $u\star(-)-\pi^*z^*$ strictly raises the Novikov filtration. Iterating the displayed equality therefore puts $b$ in every filtration level, so $b=0$.

Thus the inverse is the continuous map $\varphi=E\pi^*A^{-1}:S^*(X)[[\eff]]\to QS^*(X)$. Modulo $F^1$ we have $\varphi\equiv\pi^*$. The transported product
$a\star_{\mathrm{small}}b:=z^*\big(\varphi(a)\star\varphi(b)\big)$
thus satisfies
$$a\star_{\mathrm{small}}b\equiv z^*(\pi^*a\star\pi^*b)\equiv ab\pmod{F^1}.$$
Its unit is $z^*u$, which is congruent to $1$ modulo $F^1$. Thus $QS^*(X)$ is a deformation of $S^*(X)$.
\end{proof}

\begin{example}[The idempotent to first order]\label{ex:ufirst} Proposition \ref{prop:loworder} lets us compute $u$ modulo $F^2$. For $d$ with $\omega\cdot d=1$, put
\[
A_d:=(\ev_3)_!1\in S^*(X),\qquad B_d:=(\ev_2\times\idt)_!K_2\big(L_1\dl,L_2\dl\otimes U\dl\big)\in DS^*(X),
\]
pushed forward from $M_3(d)$ and $M_2(d)\times B\GM$, respectively. By Proposition \ref{prop:loworder}, $\epsilon_0=1\star1-1\equiv\sum_{\omega\cdot d=1}Q^d(\pi^*A_d+B_d)$ modulo $F^2$. Since $\epsilon_1\in F^2$, we have $u\equiv u_1=1+\epsilon_0-2\,(1\star\epsilon_0)$, and since $\epsilon_0\in F^1$, $1\star\epsilon_0\equiv\pi^*z^*\epsilon_0$ modulo $F^2$. Hence
\[
u\equiv1+\sum_{\omega\cdot d=1}Q^d\big(B_d-2\pi^*z^*B_d-\pi^*A_d\big)\pmod{F^2}.
\]
In ordinary cohomology $B_d=0$, and $A_d=0$ by the fundamental class axiom, since $\ev_3$ factors through the forgetful map $M_3(d)\to M_2(d)$ forgetting the first marked point; so $u\equiv1$. In $K$-theory, with the Bott element suppressed, $B_d=-\pi^*C_d$ with $C_d:=(\ev_2)_!1$ pushed forward from $M_2(d)$. If moreover $1$ pushes forward to $1$ along the forgetful map, as for virtual structure sheaves \cite{LeeQK}, then $A_d=C_d$. Again $u\equiv1$, consistent with Appendix \ref{app:coordinates}.\end{example}

We summarize the above in the following theorem.

\begin{theorem}\label{thm:main}\pdfbookmark[3]{\thetheorem. Quantum S-cohomology}{qg.thm:main} Let $S$ be an $S$-theory and $X$ a smooth projective variety. Then $QS^*(X)$, with the product $\star$, is a graded-commutative, associative and unital $\Nov$-algebra with unit $u$. Via the isomorphism $z^*:QS^*(X)\to S^*(X)[[\eff]]$, $\star$ is a formal deformation of the multiplication on $S^*(X)$ in the sense of Proposition~\ref{prop:deformation}.\footnote{We make no assertion of flatness over $\Nov$.} The same holds if the operations on $S^*$ are given directly as in the remark following Definition~\ref{def:S}. \end{theorem}

\begin{remark}
For ordinary rational cohomology and periodized algebraic $K_0$ the weights are given directly by the finite formulas in the remark after Lemma~\ref{lem:KJ}. See Appendix~\ref{app:coordinates} for the comparison of products under the indicated pairing hypotheses. In rational cohomology we use the comparison of the derived virtual class with the Behrend--Fantechi class \cite[\S3.3]{KhanVFC}, followed by its Betti cycle class. The comparison is compatible with realization since the specialization, the Thom isomorphism and the proper trace used to define the class commute with realization. In $K$-theory, Mann and Robalo identify the class of the structure sheaf of the derived stable-map space in $G$-theory with the virtual structure sheaf of \cite{LeeQK}, and compare the resulting invariants \cite[Proposition~4.3.2, Corollary~4.3.3]{MR}.
\end{remark}

\subsection{The invariant pairing}\label{subsec:invariant}
Write $\int_Y$ for Gysin pushforward to a point when $Y\to\pt$ lies in $P$. Define the three-point form on descendants by continuous extension of
\begin{equation}\label{eq:three}
 \triple(a,b,c)=\sum_{\delta\in\eff}Q^\delta
 \int_{M_3(\delta)}J_1^*a\,J_2^*b\,J_3^*c .
\end{equation}
It is graded symmetric by permuting the markings. The next assertion uses no K\"unneth or nilpotence hypothesis.

\begin{proposition}\label{prop:pairing}\pdfbookmark[3]{\thetheorem. The invariant pairing}{qg.prop:pairing}
For any four descendants,
\begin{equation}\label{eq:cut}
 \triple(a\star b,c,d)=\triple(a,b,c\star d).
\end{equation}
On $QS^*(X)$ the graded-symmetric $\Nov$-bilinear form $\eta(x,y)=\triple(x,y,u)$ satisfies
\begin{equation}\label{eq:invar}
 \eta(x\star y,w)=\triple(x,y,w)=\eta(x,y\star w).
\end{equation}
If $S^*(X)$ is finite projective over $R_S$ and its classical integration pairing is perfect, $\eta$ is perfect, with the same degree shift $-2\dim X$.
\end{proposition}

\begin{proof}
For a partition $ij|kl$ define the scalar four-point expression
\[
 I_{ij|kl}(a,b,c,d)=\sum_\delta Q^\delta\int_{M_4(\delta)}
 J_1^*a\,J_2^*b\,J_3^*c\,J_4^*d\,s^*1_{p(ij|kl)}.
\]
For $12|34$ Lemma~\ref{baby WDVV} and projection turn this into the sum over $\bd=(d_0,\ldots,d_r)$, $r\geq1$, of
\[
 Q^{w(\bd)}\int_{M_4(\bd)}
 J_1^*a\,J_2^*b\,J_3^*c\,J_4^*d\,K_r(N_1,\ldots,N_r),
\]
where the four $J_i$ now use the surviving markings. Cutting at the last node realizes the chain as
\[
 R_{(d_0,\ldots,d_{r-1})}\times_{X\times B\GM} M_3(d_r)
\]
using $h$ and the receiving $J_1$. Exactly as in Theorem~\ref{thm:assoc}, the inner pending normal becomes $N_r$. By base change and projection, summing gives $\triple(a\star b,c,d)$.

Alternatively, keep $M_3(d_0)$ as receiving vertex with third marking at the cut. Start with the two inputs $c,d$ on $M_3(d_r)$ and traverse the intermediate two-point factors in reverse order, interchanging their markings. This identifies the same chain with
\[
 M_3(d_0)\times_{X\times B\GM}R_{(d_r,\ldots,d_1)}
\]
using $J_3$ and $h$. The list of normals becomes $N_r,\ldots,N_1$. Simultaneous relabelling preserves $K_r$ by \eqref{eq:KJexpansion}. Projection, keeping the insertion order $a,b,c,d$, now gives $\triple(a,b,c\star d)$. This proves \eqref{eq:cut}. Comparing the two point classes as in Theorem~\ref{thm:assoc} gives also
\begin{equation}\label{eq:scalarWDVV}
 \triple(a\star b,c,d)=(-1)^{|a|(|b|+|c|)}\triple(b\star c,a,d)
\end{equation}
for homogeneous inputs.

On the summand, $w\star u=w$, so applying \eqref{eq:cut} with last input $u$ gives the first equality of \eqref{eq:invar}. Graded symmetry and the same calculation give the second. Under Proposition~\ref{prop:deformation}, the constant term is $\int_X xy$ since $M_3(0)=X$ and $u\equiv1$. For a finite projective module, duality commutes with this completed scalar extension, as one sees by expressing the module as a summand of a finite free module. Use the inverse of the classical pairing to identify the adjoint of $\eta$ with the identity plus an operator raising the filtration. Its geometric-series inverse proves perfectness.
\end{proof}

This assertion concerns the algebra with its small product. For a product varying with bulk insertions, the flatness required of a Frobenius metric \cite{Dubrovin} imposes additional differential equations. We study these in \cite{PartII}.

\appendix

\section{A coordinate description of the product}\label{app:coordinates}

In Section~\ref{sec:product} we defined the product by matching evaluations in $X$. To write this in coordinates we have to raise the last index of the three-point correlator $C_{ABC}$. We do this with a tensor $\Prp^{CD}$, so that $D$ records the output. Contracting $D$ in turn with a second three-point correlator gives the four-point correlator on the boundary. Thus we are interested in
\[
 \sum_C C_{ABC}\Prp^{CD}
 \qquad\text{and}\qquad
 \sum_{C,D} C_{ABC}\Prp^{CD}C_{D\Gamma E}.
\]
We call $\Prp$ the \emph{descendant propagator}. It gives the contraction along the edge joining the two vertices, allowing any number of intervening two-pointed maps. In defining our product we were quite particular about which point was outgoing. It is therefore worth observing that the two ends of the propagator are interchangeable. For its relation to the inverse pairing on the quantum summand see Corollary~\ref{cor:inversepairing}.

\subsection{Hypotheses and notation}\label{subsec:hypotheses}
Throughout this appendix we take $S^*$ and $X$ as in Theorem~\ref{thm:main}. Write $R_S=S^*(\pt)$. We make the following additional assumptions.
\begin{itemize}
\item[(H1)] (\emph{Formal group law and substitution}.) There is a graded formal group law $F(u,v)=u+v+\sum_{i,j\geq1}c_{ij}u^iv^j$ over $R_S$, with $|c_{ij}|=2-2i-2j$, giving $e(L\otimes M)=F(e(L),e(M))$. We require the natural power series identification
\[
 S^*(Y\times B\GM)=S^*(Y)[[z]],\qquad z=e(U)
\]
in the graded sense, for the spaces used below, including products of copies of $B\GM$. Pullback along a classifying map is substitution of the corresponding Euler class wherever we use this description. Euler classes of lines on the stable-map spaces and their fiber products over $X$ are nilpotent. On their products with $B\GM$ we use the $z$-adic topology. Thus the substitutions below take place in nilpotent ideals or in their sum with the ideal of formal variables.
\item[(H2)] (\emph{K\"unneth.}) $S^*(X)$ is a free $R_S$-module of finite rank, concentrated in even degrees, and the external product $S^*(X)\otimes_{R_S}S^*(X)\to S^*(X\times X)$ is an isomorphism.
\item[(H3)] (\emph{Poincar\'e duality.}) With $p:X\to\pt$ the projection, the pairing $g(a,b):=p_!(ab)$ on $S^*(X)$ is perfect.
\end{itemize}
Since $e(\OO)=0$, (H1) gives $e(L^\vee)=\iota(e(L))$ for these substitutions, where $\iota$ is the formal inverse. Ordinary rational cohomology satisfies the hypotheses when $H^{\mathrm{odd}}(X;\mathbf Q)=0$. Indeed the stable-map stacks and their matching spaces have finite rational cohomological dimension, by passage to the coarse space with rational coefficients. The evenness in (H2) keeps signs out of the matrix formulas. For algebraic $K$-theory we give a separate computation under (H2)--(H3) at the end. These two assumptions hold, for example, for a smooth projective variety with an algebraic cell decomposition. In that computation the finiteness of the polynomial inclusion--exclusion formula replaces (H1).

Fix a homogeneous $R_S$-basis $\{\phi_\alpha\}$ of $S^*(X)$, write $g_{\alpha\beta}=g(\phi_\alpha,\phi_\beta)$ and let $(g^{\alpha\beta})$ be the inverse matrix. By (H1),
\[
DS^*(X)=S^*(X\times B\GM)\cong S^*(X)[[z]],
\]
and we write $e_{\alpha,k}:=\pi^*\phi_\alpha\,z^k$, the \emph{descendant state} usually denoted $\tau_k(\phi_\alpha)$. Since $J_i=\ev_i\times L_i$ classifies $L_i$, we have
\[
J_i^*e_{\alpha,k}=\ev_i^*\phi_\alpha\,\psi_i^k,\qquad \psi_i:=e(L_i).
\]
For $\gamma_1,\ldots,\gamma_n\in S^*(X)$ and $k_1,\ldots,k_n\geq0$ we define descendant correlators
\[
\langle\tau_{k_1}\gamma_1,\ldots,\tau_{k_n}\gamma_n\rangle_{0,n,d}:=(p_{M_n(d)})_!\Big(\prod_{i=1}^n\ev_i^*\gamma_i\,\psi_i^{k_i}\Big)\in R_S,
\]
where $p_{M_n(d)}:M_n(d)\to\pt$, which lies in $P$. For a general descendant input $a$ at marking $i$, the corresponding factor in the integrand is $J_i^*a$. We use multi-indices $A=(\alpha,k)$ and write
\[
C_{ABC}:=\sum_{d\in\eff}Q^d\langle e_A,e_B,e_C\rangle_{0,3,d},\qquad B_{AB}:=\sum_{d\neq0}Q^d\langle e_A,e_B\rangle_{0,2,d}.
\]
Thus $C_{ABC}=\triple(e_A,e_B,e_C)$ is symmetric, and we also write $C_{abC}=\triple(a,b,e_C)$ for general inputs. Interchanging the markings shows that the two-point tensor $B_{AB}$ is symmetric as well.

\subsection{The classes \texorpdfstring{$K_J$}{KJ} in terms of the formal group law}
For $r\geq1$ let $F^{(r)}(x_1,\ldots,x_r)$ denote the iterated formal sum, which by associativity and commutativity of $F$ does not depend on the order. Every monomial of $F^{(r)}$ involves a nonempty set of variables, and we let $\Theta_r(x_1,\ldots,x_r)$ be defined by
\[
x_1\cdots x_r\,\Theta_r(x_1,\ldots,x_r)=\big(\text{the sum of the monomials of }F^{(r)}\text{ involving all of }x_1,\ldots,x_r\big).
\]
Thus $\Theta_1=1$ and $\Theta_2(u,v)=\sum_{i,j\geq1}c_{ij}u^{i-1}v^{j-1}$. For a finite set $J$ we write $\Theta_J$ for $\Theta_{|J|}$ in variables indexed by $J$. Grouping the monomials of $F^{(r)}$ according to the set of variables they involve gives
\begin{equation}\label{eq:Fdecomp}
F^{(r)}(x_1,\ldots,x_r)=\sum_{\emptyset\neq J\subseteq\{1,\ldots,r\}}\Theta_J(x_J)\prod_{j\in J}x_j.
\end{equation}

\begin{lemma}\label{lem:KJTheta} Under (H1), for any collection of line bundles for which the substitutions are defined,
\[
 K_J(\{L_j\})=\Theta_J\big(e(L_j):j\in J\big).
\]
\end{lemma}

\begin{proof}
By naturality and (H1) it suffices to work with the universal lines on $(B\GM)^J$, with Euler classes $z_j$. We induct on $|J|$, starting with $K_1=\Theta_1=1$. The left sides of \eqref{eq:KJ} and \eqref{eq:Fdecomp} agree by the formal group law. The terms indexed by proper nonempty subsets agree by induction. Subtraction therefore gives
\[
 \left(K_J-\Theta_J(z_j:j\in J)\right)\prod_{j\in J}z_j=0.
\]
Multiplication by the indicated monomial is injective in $R_S[[z_j:j\in J]]$, even with zero divisors in $R_S$. Cancel there and then pull back. This argument never divides by an Euler class on a stable-map stack.
\end{proof}

\subsection{The descendant propagator}
The product \eqref{eq:star} involves the classes $K_{r+1}(N^R_1,\ldots,N^R_{r+1})$ on $R_\bd$, $\bd=(d_0,\ldots,d_r)$. Write $x_s$ for the Euler class of the outgoing cotangent line of the $s$th factor ($0\leq s\leq r$; for $s=0$ this is the third marked point of $M_3(d_0)$) and $y_s$ for that of the ingoing cotangent line of the $s$th factor ($1\leq s\leq r$). By (H1) and Lemma \ref{lem:KJTheta},
\[
e(N^R_s)=\iota F(x_{s-1},y_s)\quad(1\leq s\leq r),\qquad e(N^R_{r+1})=\iota F(x_r,z),
\]
and $K_{r+1}(N^R_1,\ldots,N^R_{r+1})=\Theta_{r+1}\big(e(N^R_1),\ldots,e(N^R_{r+1})\big)$. We define universal coefficients $\theta_r(\mathbf k;\mathbf l;j)\in R_S$, for $\mathbf k=(k_0,\ldots,k_r)$, $\mathbf l=(l_1,\ldots,l_r)$ and $j\geq0$, by the expansion
\begin{equation}\label{eq:thetaexp}
\Theta_{r+1}\big(\iota F(x_0,y_1),\ldots,\iota F(x_{r-1},y_r),\iota F(x_r,z)\big)=\sum_{\mathbf k,\mathbf l,j}\theta_r(\mathbf k;\mathbf l;j)\prod_{s=0}^rx_s^{k_s}\prod_{s=1}^ry_s^{l_s}\,z^j.
\end{equation}
These depend only on the formal group law. For $r=0$ the left side is $\Theta_1=1$, so $\theta_0(k_0;\,;j)=\delta_{k_0,0}\delta_{j,0}$.

\begin{definition}\label{def:propagator} The \emph{descendant propagator} $\Prp$ has two upper indices and entries in $\Nov$. For $C=(\mu,k)$ and $D=(\beta,j)$ set
\begin{equation}\label{eq:propagator}
\begin{aligned}
 \Prp^{(\mu,k),(\beta,j)}
 &=\sum_{r\geq0}\ 
 \sum_{d_1,\ldots,d_r\in\eff\setminus\{0\}}
 Q^{d_1+\cdots+d_r}
 \sum_{\substack{\mathbf k,\mathbf l\\k_0=k}}
 \theta_r(\mathbf k;\mathbf l;j)\,g^{\mu\nu_1}\\
 &\hspace{1.5cm}{}\cdot
 \prod_{s=1}^r\left(
 \langle\tau_{l_s}\phi_{\nu_s},\tau_{k_s}\phi_{\mu_s}\rangle_{0,2,d_s}\,
 g^{\mu_s\nu_{s+1}}\right).
\end{aligned}
\end{equation}
Repeated internal Greek indices are summed and $\nu_{r+1}=\beta$.
\end{definition}

At $r=0$ the empty chain gives $g^{\mu\beta}\delta_{k,0}\delta_{j,0}$. Each further term inserts two-point correlators between inverse classical pairings. The coefficient $\theta_r$ depends jointly on the powers at the two ends and at the intermediate markings. For each Novikov coefficient the possible degrees and lengths are finite. Nilpotence on each two-point space then makes the sums over all internal descendant powers finite. We interpret contractions with three-point correlators coefficientwise as well. Their incident powers are bounded at each fixed degree by nilpotence on $M_3(d_0)$.

\begin{proposition}\label{prop:coordinates} Assume (H1)--(H3). Then for $a,b\in DS^*(X)$,
\begin{equation}\label{eq:coordstar}
a\star b=\sum_{C,D}C_{abC}\,\Prp^{CD}\,e_D,\qquad\text{that is,}\qquad e_A\star e_B=\sum_{C,D}C_{ABC}\,\Prp^{CD}\,e_D.
\end{equation}
\end{proposition}

\begin{proof} We first record the consequences of (H2) and (H3) that we will use. Writing $\Delta:X\to X\times X$ for the diagonal, which belongs to the class $P$ of Gysin maps, we have
\begin{equation}\label{eq:diagonal}
\Delta_!1=\sum_{\alpha,\beta}g^{\alpha\beta}\,\phi_\alpha\boxtimes\phi_\beta.
\end{equation}
Indeed, by (H2) we may write $\Delta_!1=\sum c^{\alpha\beta}\phi_\alpha\boxtimes\phi_\beta$, and by the projection formula $(p\times p)_!\big((a\boxtimes b)\,\Delta_!1\big)=p_!(ab)$ for all $a,b$; taking $a=\phi_\gamma$, $b=\phi_\delta$ gives $g\,c\,g=g$, so $c=g^{-1}$ by (H3). Next, let $f:A\to X$ and $h:B\to X$ be maps from stacks whose projections to a point lie in $P$, let $q:A\times_XB\to\pt$, and let $x\in S^*(A)$, $y\in S^*(B)$. Since $A\times_XB\to A\times B$ is the base change of $\Delta$ along $f\times h$, base change, the projection formula and \eqref{eq:diagonal} give
\begin{equation}\label{eq:fiberproductintegral}
q_!(x\,y)=\sum_{\alpha,\beta}g^{\alpha\beta}\,(p_A)_!\big(x\,f^*\phi_\alpha\big)\,(p_B)_!\big(y\,h^*\phi_\beta\big).
\end{equation}
Finally, for $c\in S^*(X)$ we have $c=\sum_{\alpha,\beta}p_!(c\,\phi_\alpha)\,g^{\alpha\beta}\phi_\beta$ by (H3).

Now fix $\bd=(d_0,\ldots,d_r)$ and write $R_\bd=R'_\bd\times B\GM$, where $R'_\bd=M_3(d_0)\times_XM_2(d_1)\times_X\cdots\times_XM_2(d_r)$. By \eqref{eq:thetaexp}, the class whose pushforward along $h(\bd)=\ev_+\times\idt$ appears in \eqref{eq:star} is
\[
\sum_{\mathbf k,\mathbf l,j}\theta_r(\mathbf k;\mathbf l;j)\,\Big(J_1^*a\,J_2^*b\prod_{s=0}^rx_s^{k_s}\prod_{s=1}^ry_s^{l_s}\Big)\boxtimes z^j.
\]
To push forward this expansion, reduce first modulo $z^N$. The projection formula shows that the pushforward preserves this ideal, since $z$ is pulled back from the target. The remaining sums are finite by (H1). By base change and projection we obtain $h(\bd)_!(y\boxtimes z^j)=\pi^*(\ev_+)_!(y)\,z^j$, and passage to the limit recovers the full series. By the last remark of the previous paragraph
\[
(\ev_+)_!(y)=\sum_{\alpha,\beta}(p_{R'_\bd})_!\big(y\,\ev_+^*\phi_\alpha\big)\,g^{\alpha\beta}\phi_\beta.
\]
Applying \eqref{eq:fiberproductintegral} $r$ times to $R'_\bd$ splits the integral into a three-point correlator $\langle a,b,\tau_{k_0}\phi_{\mu_0}\rangle_{0,3,d_0}$ and two-point correlators $\langle\tau_{l_s}\phi_{\nu_s},\tau_{k_s}\phi_{\mu_s}\rangle_{0,2,d_s}$, contracted by $g^{\mu_{s-1}\nu_s}$, with $\mu_r=\alpha$. For each fixed $k_0,\mu_0$, summing over $d_0$ with weight $Q^{d_0}$ gives $C_{ab,(\mu_0,k_0)}$. The remaining chain degrees and internal indices give $\Prp^{(\mu_0,k_0),(\beta,j)}$ by \eqref{eq:propagator}. Contract over $(\mu_0,k_0)$ and sum the output states to obtain \eqref{eq:coordstar}.\end{proof}

\begin{proposition}[Reversal of the chain]\label{prop:reversal}\pdfbookmark[3]{\thetheorem. Reversal of the chain}{qg.prop:reversal}
The descendant propagator is symmetric,
\[
 \Prp^{(\mu,k),(\beta,j)}=\Prp^{(\beta,j),(\mu,k)}.
\]
\end{proposition}
\begin{proof}
Put $D(v,w)=\iota(F(v,w))$. In \eqref{eq:thetaexp} exchange $x_0$ and $z$, and for $1\leq s\leq r$ replace $(y_s,x_s)$ by $(x_{r+1-s},y_{r+1-s})$. The list
\[
 D(x_0,y_1),\,D(x_1,y_2),\,\ldots,\,D(x_{r-1},y_r),\,D(x_r,z)
\]
is reversed because $D$ is symmetric. The power series $\Theta_{r+1}$ is invariant under this permutation. Comparing coefficients exchanges $k_0=k$ and $j$, reverses the internal pairs of exponents and interchanges the exponents in each pair.

Now reverse the degrees $(d_1,\ldots,d_r)$ and exchange the markings of every two-pointed map together with their basis labels. Its correlator is unchanged. Every $g^{-1}$ contracts in the opposite order, giving the same coefficient by symmetry. The Novikov weight is unchanged. This is an involution on the summands of \eqref{eq:propagator} interchanging the two free indices. It includes the empty chain.
\end{proof}

\begin{remark}[The four-point equation]\label{rem:coordinateWDVV}
By \eqref{eq:scalarWDVV} and Proposition~\ref{prop:coordinates}, the boundary identity in these coordinates reads
\begin{equation}\label{eq:singleP}
 \sum_{C,D} C_{ABC}\Prp^{CD}C_{D\Gamma E}
 =\sum_{C,D} C_{B\Gamma C}\Prp^{CD}C_{DAE}.
\end{equation}
This formula displays the role of the propagator between two three-point vertices. Contracting the free lower index $E$ with $\Prp^{EF}$ gives associativity in output coordinate $F$. We obtained \eqref{eq:singleP} directly from the four-point integral. In particular no cancellation of a final propagator is needed. Already the constant term of $\Prp$ annihilates all positive descendant indices, so an inverse on the full descendant space is unavailable in general.
\end{remark}

\begin{corollary}[The propagator and the inverse pairing]\label{cor:inversepairing}\pdfbookmark[3]{\thetheorem. The propagator and the inverse pairing}{qg.cor:inversepairing}
Assume (H1)--(H3). Write $\rho(y)=u\star y$ for the projection onto $QS^*(X)$ and $\eta^\flat(x)=\eta(x,-)$, with the degree shift of Proposition~\ref{prop:pairing} understood. For every $\Nov$-linear functional $\lambda$ on $QS^*(X)$,
\begin{equation}\label{eq:inversepairing}
 \sum_{C,D}\lambda\big(\rho(e_C)\big)\,\Prp^{CD}\,e_D
     =(\eta^\flat)^{-1}(\lambda)
\end{equation}
in the descendant space. In particular, projecting both indices of $\Prp$ to $QS^*(X)$ gives the inverse pairing on this summand.
\end{corollary}

\begin{proof}
By Proposition~\ref{prop:pairing} there is a unique $x\in QS^*(X)$ with $\lambda=\eta(x,-)$. For any descendant $y$, symmetry and \eqref{eq:cut} give
\[
 \lambda(\rho(y))=\triple(u\star y,u,x)
 =\triple(u,y,u\star x)=\triple(u,x,y).
\]
In particular $\lambda(\rho(e_C))=C_{uxC}$. At each Novikov degree only finitely many $C$ contribute, by nilpotence of the third cotangent class on each of the finitely many three-point spaces involved. Thus the sum in \eqref{eq:inversepairing} is defined coefficientwise in $Q$ and $z$. By \eqref{eq:coordstar} and continuity in the Novikov variables, it equals $u\star x=x$. Applying $\rho$ to the output leaves $x$ unchanged, proving the last assertion.
\end{proof}

\subsection{Examples}\label{subsec:examples}

\subsubsection*{Ordinary cohomology} Here $F(u,v)=u+v$, so $\Theta_1=1$ and $\Theta_r=0$ for $r\geq2$. Only $r=0$ contributes, $\Prp^{(\mu,k),(\beta,j)}=g^{\mu\beta}\delta_{k,0}\delta_{j,0}$, and
\[
a\star b=\sum_{\mu,\beta}C_{ab,(\mu,0)}\,g^{\mu\beta}\phi_\beta.
\]
For primary $a,b$ this is the small quantum product. Descendant inputs are allowed, but the output is always primary. By the fundamental class axiom, $1\star b=b$ for primary $b$, so $u=1$, $QS^*(X)$ is the primary summand, and Proposition \ref{prop:deformation} recovers small quantum cohomology.

\subsubsection*{Periodized algebraic \texorpdfstring{$K$}{K}-theory}
Assume (H2)--(H3) in this paragraph. On our quasi-compact stacks,
$K_0(Y\times B\GM)=K_0(Y)[U^{\pm1}]$ by the weight decomposition. A perfect complex has finitely many weights locally, hence finitely many on a quasi-compact stack. Finite Laurent sums are the natural inputs. Even the sign line $\chi$ on $B\mu_2$ satisfies $(1-\chi)^m=2^{m-1}(1-\chi)\neq0$ for $m\geq1$, so Euler nilpotence cannot be used here. Evaluate a Laurent input $a$ by the actual pullback $J_i^*a$, replacing $U$ by $L_i$. In particular the correlator $C_{ab,(\mu,0)}$ is defined directly by \eqref{eq:three}.

The finite identity $1-\prod_i L_i^\vee$ expanded in the classes $1-L_i^\vee$ gives $K_{r+1}=(-\beta)^r$. Only primary indices occur at the two ends of the propagator. Write $B_{\nu\mu}=B_{(\nu,0),(\mu,0)}$ for the primary two-point tensor. The diagonal calculation in Proposition~\ref{prop:coordinates} uses finite sums for each chain here, so it gives
\[
 \Prp^{(\mu,0),(\nu,0)}
 =\big(g^{-1}-\beta g^{-1}Bg^{-1}
   +\beta^2g^{-1}Bg^{-1}Bg^{-1}-\cdots\big)^{\mu\nu}
 =\big((g+\beta B)^{-1}\big)^{\mu\nu}.
\]
Suppressing the Bott element gives the inverse Givental--Lee quantum pairing, $G^{-1}$ for $G=g+B$. Thus
\[
 a\star b=\sum_{\mu,\nu}C_{ab,(\mu,0)}(G^{-1})^{\mu\nu}\pi^*\phi_\nu .
\]
For primary classes this is the quantum $K$-product of \cite{GiventalWDVV,LeeQK}. The $K$-theoretic string equation gives $1\star b=b$ for primary $b$, hence $u=1$. On this summand $\eta$ is the quantum pairing $G$ in the same convention.

\subsubsection*{A descendant in degree one}
Consider the hyperbolic formal group law of Example~\ref{ex:KJ} under (H1). Its two-variable coefficient has a useful second expression,
\[
 F(v,w)=\frac{v+w-\mu_1vw}{1+\mu_2vw},\qquad
 \Theta_2(v,w)=-\mu_1-\mu_2 F(v,w).
\]
The parameters have cohomological degrees $|\mu_1|=-2$ and $|\mu_2|=-4$. With degrees suppressed, $\mu_1=1$ and $\mu_2=-\lambda$ give $\Theta_2=-1+\lambda(v+w-vw)+O(\lambda^2)$. Here $v,w$ are Euler classes of normal lines, each formed from two branches. We show that the dependence on the free line can survive the integral.

Take $X=\mathbf P^1$ and let $Q$ denote degree one. The evaluations identify $M_2(1)$ with $\mathbf P^1\times\mathbf P^1$. Off the diagonal the marks lie on the degree-one component. On the diagonal a unique contracted three-pointed bubble carries them. The universal family is the blow-up of $(\mathbf P^1)^3$ along the small diagonal, with projection to the first two factors and proper transforms of the two marking sections \cite[Lemma~5]{Cox}. The relative dualizing bundle gains the exceptional divisor once, and each lifted section pulls that divisor back to the diagonal $\Delta$ in the base. Thus
\[
 L_i=\mathrm{pr}_i^*\OO(-2)\otimes\OO(\Delta),\qquad
 L_1=\OO(-1,1),\quad L_2=\OO(1,-1).
\]
Here $H^1(C,f^*T_{\mathbf P^1})=0$ by the normalization sequence, so the smooth degree-one spaces are classical also in our derived convention.

In the two-point term $B_1$ of Example~\ref{ex:ufirst} the two normal lines tensor to $U^\vee$. Their weight is therefore $-\mu_1-\mu_2\iota(z)$ with $\iota(z)=-z/(1-\mu_1z)$. For $p:\mathbf P^1\to\pt$ we have $p_!1=\mu_1$. Indeed, $x=e(\OO(1))$ satisfies $p_!x=1$ and $x^2=0$ by using two disjoint points. Push the diagonal class
\[
 \Delta_!1=F(x_1,x_2)=x_1+x_2-\mu_1x_1x_2
\]
to the second factor, with $x_i=\mathrm{pr}_i^*x$. We obtain $1=1+(p_!1-\mu_1)x$, giving the assertion by the projective bundle formula. Consequently
\[
 B_1=\mu_1(-\mu_1-\mu_2\iota(z)),\qquad
 [Qz](1\star1)=[Qz]u=\mu_1\mu_2\,1_X .
\]
The equalities follow from Proposition~\ref{prop:loworder} and Example~\ref{ex:ufirst}, since all other terms of degree one are primary.

For an explicit realization take ordinary rational cohomology with graded coefficients $R_S=\mathbf Q[t]/(t^4)$, $|t|=-2$. Set $\mu_1=t$, $\mu_2=t^2$ and put
\[
 \exp_F(x)=x-\tfrac12tx^2-\tfrac16t^2x^3+\tfrac7{24}t^3x^4.
\]
Substitution gives $\exp_F(x+y)=F(\exp_F(x),\exp_F(y))$ modulo $t^4$, so $\exp_F$ is an exponential for $F$. Let $D$ be the multiplicative characteristic class with line factor $x/\exp_F(x)$ for $x=c_1^H(L)$. This quotient denotes the inverse of $\exp_F(x)/x$, a polynomial with constant term $1$ in the nilpotent parameter. Define
\[
 f_!^S(a)=f_!^H\big(a\, D(\vT_f)\big).
\]
The tangent triangle, naturality of $D$ and the ordinary projection formula give composition, base change and exterior products. For a zero section $\vT_f=-L$, so $e^S(L)=\exp_F(x)$. Pullbacks are unchanged and the projective bundle map is the ordinary one modulo $(t)$, hence invertible by the nilpotent correction. The change of variable $x\mapsto \exp_F(x)$ is invertible on formal power series. The other hypotheses follow from rational cohomology and nilpotence of $(t)$, with perfectness checked by reduction modulo $(t)$. Thus $[Qz](1\star1)=t^3\,1_X\ne0$. In this example primary classes are not closed under the product, and the lifted unit has a genuine descendant term.

We can now see why the projection in Corollary~\ref{cor:inversepairing} matters. Write $\Prp(v,w)$ for the series recording the two free powers of the propagator, with coefficient of $v^kw^j$ equal to
$\sum_{\mu,\nu}\Prp^{(\mu,k),(\nu,j)}\phi_\mu\otimes\phi_\nu$.
At degree one there is just one two-point factor. Since $L_1\otimes L_2$ is trivial there, the tensor product of the two normal lines has Euler class $\iota(F(v,w))$. The weight is independent of the internal lines. The two evaluations are the projections of $\mathbf P^1\times\mathbf P^1$, so the remaining integral factors into two classical integrals. Contracting each with $g^{-1}$ gives $1_X$ at each end. Thus
\[
\begin{aligned}
 {}[Q]\Prp(v,w)
 &=\big(-t-t^2\iota(F(v,w))\big)\,1_X\otimes 1_X\\
 &=\big(-t+t^2(v+w)+t^3(v^2+vw+w^2)\big)\,1_X\otimes 1_X .
\end{aligned}
\]
In particular $[Qvw]\Prp=t^3\,1_X\otimes 1_X\ne0$. Every state in $QS^*(X)$ is primary modulo $Q$. Hence a tensor from two copies of that summand can have positive powers at both ends only starting at order $Q^2$. The full descendant propagator therefore contains information beyond the inverse pairing on $QS^*(X)$.


\begin{thebibliography}{99}

\bibitem{AB}
Mohammed Abouzaid and Andrew J. Blumberg,
\emph{Arnold conjecture and Morava $K$-theory},
preprint, 2021.
\url{https://arxiv.org/abs/2103.01507}.

\bibitem{AbBai}
Mohammed Abouzaid and Shaoyun Bai,
\emph{Bordism and resolution of singularities, with applications to Gromov--Witten theory},
preprint, 2024.
\url{https://arxiv.org/abs/2412.04451}.

\bibitem{ABGHR}
Matthew Ando, Andrew J. Blumberg, David Gepner, Michael J. Hopkins and Charles Rezk,
\emph{Units of ring spectra, orientations and Thom spectra via rigid infinite loop space theory},
Journal of Topology \textbf{7} (2014), no. 4, 1077--1117.
\url{https://doi.org/10.1112/jtopol/jtu009}.

\bibitem{AMS21}
Mohammed Abouzaid, Mark McLean and Ivan Smith,
\emph{Complex cobordism, Hamiltonian loops and global Kuranishi charts},
preprint, 2021.
\url{https://arxiv.org/abs/2110.14320}.

\bibitem{AMS24}
Mohammed Abouzaid, Mark McLean and Ivan Smith,
\emph{Gromov--Witten invariants in complex and Morava-local $K$-theories},
Geometric and Functional Analysis \textbf{34} (2024), 1647--1733.
\url{https://doi.org/10.1007/s00039-024-00697-4}.

\bibitem{ACB}
Omar Antol\'in-Camarena and Tobias Barthel,
\emph{A simple universal property of Thom ring spectra},
Journal of Topology \textbf{12} (2019), no.~1, 56--78.
\url{https://doi.org/10.1112/topo.12084}.

\bibitem{AOV}
Dan Abramovich, Martin Olsson and Angelo Vistoli,
\emph{Tame stacks in positive characteristic},
Annales de l'Institut Fourier \textbf{58} (2008), no. 4, 1057--1091.
\url{https://doi.org/10.5802/aif.2378}.

\bibitem{Behrend}
Kai Behrend,
\emph{Gromov--Witten invariants in algebraic geometry},
Inventiones Mathematicae \textbf{127} (1997), no. 3, 601--617.

\bibitem{BF}
Kai Behrend and Barbara Fantechi,
\emph{The intrinsic normal cone},
Inventiones Mathematicae \textbf{128} (1997), no. 1, 45--88.

\bibitem{BK}
Emile Bouaziz and Adeel A. Khan,
\emph{Equivariant elliptic cohomology via loop spaces},
preprint, 2026.
\url{https://arxiv.org/abs/2611.05707}.

\bibitem{PartII}
E.~Bouaziz and Y.-P.~Lee,
\emph{A framework for quantum generalized cohomology. Part II. Bulk deformations and Frobenius metrics},
in preparation.

\bibitem{BM}
Kai Behrend and Yuri Manin,
\emph{Stacks of stable maps and Gromov--Witten invariants},
Duke Mathematical Journal \textbf{85} (1996), no. 1, 1--60.
\url{https://doi.org/10.1215/S0012-7094-96-08501-4}.

\bibitem{Blanc}
Anthony Blanc,
\emph{Topological $K$-theory of complex noncommutative spaces},
Compositio Mathematica \textbf{152} (2016), no. 3, 489--555.
\url{https://doi.org/10.1112/S0010437X15007617}.

\bibitem{BSY}
Robert Burklund, Tomer M. Schlank and Allen Yuan,
\emph{The chromatic Nullstellensatz},
Annals of Mathematics, to appear.
\url{https://arxiv.org/abs/2207.09929}.

\bibitem{CG}
Tom Coates and Alexander Givental,
\emph{Quantum cobordisms and formal group laws},
in: \emph{The Unity of Mathematics}, Progress in Mathematics \textbf{244}, Birkh\"auser, Boston, 2006, 155--171.
\url{https://doi.org/10.1007/0-8176-4467-9_4}.

\bibitem{Costello}
Kevin Costello,
\emph{Higher genus Gromov--Witten invariants as genus zero invariants of symmetric products},
Annals of Mathematics \textbf{164} (2006), no. 2, 561--601.
\url{https://doi.org/10.4007/annals.2006.164.561}.
Section and proposition numbers refer to the arXiv version (v4), \url{https://arxiv.org/abs/math/0303387v4}.

\bibitem{Cox}
Jonathan Andrew Cox,
\emph{A presentation for the Chow ring $A^*(\overline M_{0,2}(\mathbf P^1,2))$},
Ph.D. thesis, Oklahoma State University, 2004.
\url{https://arxiv.org/abs/math/0505112}.

\bibitem{DM}
Pierre Deligne and David Mumford,
\emph{The irreducibility of the space of curves of given genus},
Publications Math\'ematiques de l'IH\'ES \textbf{36} (1969), 75--109.

\bibitem{DVV}
Robbert Dijkgraaf, Herman Verlinde and Erik Verlinde,
\emph{Topological strings in $d<1$},
Nuclear Physics B \textbf{352} (1991), no. 1, 59--86.

\bibitem{Dubrovin}
Boris Dubrovin,
\emph{Geometry of $2$D topological field theories},
in: \emph{Integrable Systems and Quantum Groups (Montecatini Terme, 1993)}, Lecture Notes in Mathematics \textbf{1620}, Springer, Berlin, 1996, 120--348.

\bibitem{CP}
Christian Forero-Pulido and Paolo Tomasini,
\emph{Equivariant TMF-Hochschild Homology},
preprint, 2026.
\url{https://arxiv.org/abs/2612.15074v1}.

\bibitem{FP}
William Fulton and Rahul Pandharipande,
\emph{Notes on stable maps and quantum cohomology},
in: \emph{Algebraic Geometry---Santa Cruz 1995}, Proceedings of Symposia in Pure Mathematics \textbf{62}, Part 2, American Mathematical Society, Providence, RI, 1997, 45--96.

\bibitem{GR}
Dennis Gaitsgory and Nick Rozenblyum,
\emph{A Study in Derived Algebraic Geometry, Vol. I: Correspondences and Duality},
Mathematical Surveys and Monographs \textbf{221}, American Mathematical Society, Providence, RI, 2017.

\bibitem{GiventalWDVV}
Alexander Givental,
\emph{On the WDVV equation in quantum $K$-theory},
Michigan Mathematical Journal \textbf{48} (2000), 295--304.

\bibitem{GS}
J. P. C. Greenlees and Hal Sadofsky,
\emph{The Tate spectrum of $v_n$-periodic complex oriented theories},
Mathematische Zeitschrift \textbf{222} (1996), 391--405.

\bibitem{Grojnowski}
Ian Grojnowski,
\emph{Delocalised equivariant elliptic cohomology},
in: \emph{Elliptic Cohomology: Geometry, Applications, and Higher Chromatic Analogues}, London Mathematical Society Lecture Note Series \textbf{342}, Cambridge University Press, Cambridge, 2007, 114--121.

\bibitem{HA}
Jacob Lurie,
\emph{Higher Algebra},
book draft, 2017.
\url{https://www.math.ias.edu/~lurie/papers/HA.pdf}.

\bibitem{HovStr}
Mark Hovey and Neil P. Strickland,
\emph{Morava $K$-theories and localisation},
Memoirs of the American Mathematical Society \textbf{139} (1999), no.\ 666.

\bibitem{HiS}
Amanda Hirschi and Mohan Swaminathan,
\emph{Global Kuranishi charts and a product formula in symplectic Gromov--Witten theory},
preprint, 2022.
\url{https://arxiv.org/abs/2212.11797}.

\bibitem{HLaw}
Michael J. Hopkins and Tyler Lawson,
\emph{Strictly commutative complex orientation theory},
Mathematische Zeitschrift \textbf{290} (2018), 83--101.

\bibitem{HTT}
Jacob Lurie,
\emph{Higher Topos Theory},
Annals of Mathematics Studies \textbf{170}, Princeton University Press, Princeton, NJ, 2009.

\bibitem{HL}
Michael Hopkins and Jacob Lurie,
\emph{Ambidexterity in $K(n)$-Local Stable Homotopy Theory},
preprint, 2013.
\url{https://www.math.ias.edu/~lurie/papers/Ambidexterity.pdf}.

\bibitem{HS}
Mark Hovey and Hal Sadofsky,
\emph{Tate cohomology lowers chromatic Bousfield classes},
Proceedings of the American Mathematical Society \textbf{124} (1996), no. 11, 3579--3585.
\url{https://doi.org/10.1090/S0002-9939-96-03495-8}.

\bibitem{HK}
Irit Huq-Kuruvilla,
\emph{Multiplicative quantum cobordism theory},
preprint, 2021.
\url{https://arxiv.org/abs/2101.09305}.

\bibitem{Kato}
Fumiharu Kato,
\emph{Log smooth deformation and moduli of log smooth curves},
International Journal of Mathematics \textbf{11} (2000), no. 2, 215--232.

\bibitem{KhanK}
Adeel A. Khan,
\emph{$K$-theory and $G$-theory of derived algebraic stacks},
Japanese Journal of Mathematics \textbf{17} (2022), no. 1, 1--61.
\url{https://doi.org/10.1007/s11537-021-2110-9}.

\bibitem{KhanVFC}
Adeel A. Khan,
\emph{Intersection theory on derived stacks},
preprint, revised 2026.
\url{https://arxiv.org/abs/1909.01332v2}.

\bibitem{KhanLisse}
Adeel A. Khan,
\emph{Lisse extensions of weaves},
preprint, 2025.
\url{https://arxiv.org/abs/2501.04114}.

\bibitem{KhanWeaves}
Adeel A. Khan,
\emph{Weaves},
preliminary manuscript.
\url{https://www.preschema.com/papers/weaves.pdf}.

\bibitem{KR}
Adeel A. Khan and David Rydh,
\emph{Virtual Cartier divisors and blow-ups},
preprint, 2018.
\url{https://arxiv.org/abs/1802.05702}.

\bibitem{KM}
Maxim Kontsevich and Yuri Manin,
\emph{Gromov--Witten classes, quantum cohomology, and enumerative geometry},
Communications in Mathematical Physics \textbf{164} (1994), no. 3, 525--562.

\bibitem{LeeQK}
Y.-P. Lee,
\emph{Quantum $K$-theory I: Foundations},
Duke Mathematical Journal \textbf{121} (2004), no. 3, 389--424.
\url{https://doi.org/10.1215/S0012-7094-04-12131-1}.

\bibitem{LMP}
Fran\c{c}ois Lalonde, Dusa McDuff and Leonid Polterovich,
\emph{Topological rigidity of Hamiltonian loops and quantum homology},
Inventiones Mathematicae \textbf{135} (1999), no. 2, 369--385.

\bibitem{LurieEll}
Jacob Lurie,
\emph{A survey of elliptic cohomology},
in: \emph{Algebraic Topology: The Abel Symposium 2007}, Abel Symposia \textbf{4}, Springer, Berlin, 2009, 219--277.

\bibitem{MMSS}
M.~A.~Mandell, J.~P.~May, S.~Schwede and B.~Shipley,
\emph{Model categories of diagram spectra},
Proceedings of the London Mathematical Society (3) \textbf{82} (2001), no.~2, 441--512.

\bibitem{MR}
Etienne Mann and Marco Robalo,
\emph{Brane actions, categorifications of Gromov--Witten theory and quantum $K$-theory},
Geometry \& Topology \textbf{22} (2018), no. 3, 1759--1836.
\url{https://doi.org/10.2140/gt.2018.22.1759}.

\bibitem{LT}
Jun Li and Gang Tian,
\emph{Virtual moduli cycles and Gromov--Witten invariants of algebraic varieties},
Journal of the American Mathematical Society \textbf{11} (1998), no. 1, 119--174.

\bibitem{Quillen}
Daniel Quillen,
\emph{On the formal group laws of unoriented and complex cobordism theory},
Bulletin of the American Mathematical Society \textbf{75} (1969), 1293--1298.

\bibitem{Ravenel}
Douglas C. Ravenel,
\emph{Complex Cobordism and Stable Homotopy Groups of Spheres},
second edition, AMS Chelsea Publishing, Providence, RI, 2004.

\bibitem{RT}
Yongbin Ruan and Gang Tian,
\emph{A mathematical theory of quantum cohomology},
Journal of Differential Geometry \textbf{42} (1995), no. 2, 259--367.

\bibitem{Scholze}
Peter Scholze,
\emph{Six-Functor Formalisms},
lecture notes, 2025.
\url{https://arxiv.org/abs/2510.26269}.

\bibitem{STV}
Timo Sch\"urg, Bertrand To\"en and Gabriele Vezzosi,
\emph{Derived algebraic geometry, determinants of perfect complexes, and applications to obstruction theories for maps and complexes},
Journal f\"ur die reine und angewandte Mathematik \textbf{702} (2015), 1--40.
\url{https://doi.org/10.1515/crelle-2013-0037}.

\bibitem{Senger}
Andrew Senger,
\emph{Obstruction theory and the level $n$ elliptic genus},
Compositio Mathematica \textbf{159} (2023), 2000--2021.
\url{https://doi.org/10.1112/S0010437X23007406}.

\bibitem{Volpe}
Marco Volpe,
\emph{The six operations in topology},
Journal of Topology \textbf{18} (2025), no. 4, e70050.
\url{https://doi.org/10.1112/topo.70050}.

\bibitem{Witten}
Edward Witten,
\emph{Two-dimensional gravity and intersection theory on moduli space},
Surveys in Differential Geometry \textbf{1} (1991), 243--310.

\end{thebibliography}
\end{document}